\documentclass[11 pt]{amsart}
\usepackage{amscd,amsfonts,amssymb,amsmath}
\usepackage{hyperref}
\usepackage{epsfig}

\usepackage{bbm}

\newtheorem{theorem}{Theorem}[section]
\newtheorem{corollary}[theorem]{Corollary}
\newtheorem{lemma}[theorem]{Lemma}
\newtheorem{proposition}[theorem]{Proposition}
\newtheorem{example}[theorem]{Example}

\theoremstyle{remark}
\newtheorem{remark}[theorem]{Remark}
\newtheorem{definition}[theorem]{Definition}

\newtheorem{question}[theorem]{Question}

\newtheorem*{ack}{Acknowledgement}

\usepackage[all,cmtip]{xy}
\usepackage{xcolor}

\usepackage{comment}

\newcommand{\Aut}{\operatorname{Aut}}

\newcommand{\Conj}{\operatorname{Conj}}
\newcommand{\Core}{\operatorname{Core}}

\newcommand{\cl}{\operatorname{cl}}

\newcommand{\Inn}{\operatorname{Inn}}

\newcommand{\R}{\operatorname{R}}

\newcommand{\id}{\mathrm{id}}

\newcommand{\od}{\mathbin{\overline{\cdot}}}
\newcommand{\dd}{\mathbin{\underline{\cdot}}}

\newcommand{\bZ}{\mathbb Z}

\usepackage{graphicx}

\graphicspath{ {figs/} }

\usepackage{pict2e}

\usepackage{tikz}
\usetikzlibrary{arrows.meta,decorations.markings}

\tikzset{
  ->-/.style={
    decoration={markings,mark=at position 0.95 with {\arrow{Stealth}}},
    postaction={decorate}
  }
}
\usepackage{float}
\usepackage[mathscr]{euscript}
\usepackage{enumerate}
\usepackage{epsfig}
\usepackage { hyperref }
\usepackage { graphics }
\usepackage { graphicx }

\begin{document}


\title[A Cohomology Theory for Singquandles and Invariants of Singular Links]{A Cohomology Theory for Singquandles and State-Sum invariants of singular links }


\author{V. G. Bardakov}
\author{M. Elhamdadi}
\author{T. A. Kozlovskaya}
\author{I. M. Nikonov}

\date{\today}

\address{Sobolev Institute of Mathematics, 4 Acad. Koptyug avenue, 630090, Novosibirsk, Russia.}
\address{Mathematics Department, University of South Florida, Tampa FL, USA.}
\email{emohamed@usf.edu}
\address{Novosibirsk State Agrarian University, Dobrolyubova street, 160, Novosibirsk, 630039, Russia.}

\address{Regional Scientific and Educational Mathematical Center of Tomsk State University, 36 Lenin Ave., Tomsk, Russia.}
\email{bardakov@math.nsc.ru}

\address{Regional Scientific and Educational Mathematical Center of Tomsk State University, 36 Lenin Ave., 14, 634050, Tomsk, Russia.}
\email{t.kozlovskaya@math.tsu.ru}

\address{Department of Mathematics and Mechanics
Moscow State University
119899 Moscow
RUSSIA}
\email{nim@mail.ru}


\begin{abstract}

Singquandles are algebraic systems whose axioms come from the oriented Reidemeister moves of diagrams of singular knots and links.
We give an equivalent definition of an oriented
singquandle as a 3-groupoid, show that one of its
axioms is redundant, and study verbal singquandles on groups.  These include singquandles on conjugation quandles and on core quandles; for core quandles of free groups,  we relate them to palindromes.

Furthermore, we develop, for the first time, a  cohomology theory for singracks and singquandles. We show that singquandle $2$-cocycles and the singular
shadow $3$-cocycles  arising from shadow colorings are exactly the cocycles of
this theory that satisfy
some compatibility condition,
 and that each of them
gives a state-sum invariant of singular links.  We also study extensions of
singquandles by quandle modules and dynamical cocycles.  Finally, we provide explicit examples of singular knots that have the same number of
singquandle colorings but are distinguished by the state-sun invariant.

\end{abstract}
\maketitle
\tableofcontents

\section{Introduction}
A quandle is an algebraic system with a single binary operation that satisfies axioms encoding the three Reidemeister moves of planar diagrams of links in the 3-space. These algebraic objects show appearance in diverse areas of mathematics, namely, knot theory \cite{Joyce, Matveev}, group theory \cite{Elhamdadi2012, BarTimSin}, set-theoretic solutions to the Yang-Baxter equations \cite{CES, BES}.  Motivated by the study of link invariants, singular braids and singular knots were introduced by J. C. Baez \cite{Baez} and J. S. Birman \cite{Bir}.  
Since then, considerable effort has been devoted to understanding the structure of singular braids and singular knots \cite{BK2025, BCK, KS}.  The numerical knot invariants introduced by Vassiliev \cite{Vass}, now called
finite type invariants, are based on a simple skein relation: the value on a singular crossing is the difference of the values on its positive and negative resolutions.  A singquandle is an algebraic structure whose axioms are motivated by the generalized Reidemeister moves in singular knot theory \cite{CEHN}.  In \cite{BEHY} a generating set of the generalized Reidemeister moves for oriented singular links was given and used to show that the set of colorings of a singular knot by the algebraic structure is an invariant of oriented singular knots.   Singquandle shadow colorings were introduced in \cite{CCE}  and used to construct polynomial invariants of singular links.  A cohomology theory of quandles was developed in \cite{CJKLS} to define invariants of classical knots and knotted surfaces in state-sum form.  Three knot invariants were defined in  \cite{CEGS} using cocycle of the generalized cohomology proposed in \cite{AG}.  The quandle cocycle invariant was extended to singular links by assigning weight functions at both regular and singular crossings in \cite{CCEH} and used to distinguish singular links.  In the latter article, there was no mention of a full cohomology theory of singquandles.  We develop, for the first time, a cohomology theory of singquandles and show that $2$-cocycles and the singular shadow $3$-cocycles arising from shadow colorings are exactly the cocycles of this theory.

In this article, we also give an equivalent definition of an oriented singquandle as a 3-groupoid, show that one of its axioms is redundant, and study verbal singquandles on groups.  These include singquandles on conjugation quandles and on core quandles; for core quandles of free groups,  we relate them to palindromes.

 The paper is organized as follows. In Section~\ref{sec-prelim}, we review some basics of quandles with examples.  In Section~\ref{Sec3}, we recall the basics of singular braids and singular links.  Section~\ref{Sec4} deals with singquandles.  We give an equivalent definition of an oriented
singquandle as a 3-groupoid, show that one of its
axioms is redundant, and study verbal singquandles on groups.  Section~\ref{Sec6} deals with cocycle invariants of singular links using $2$-cocycles while Section~\ref{Sec7} introduces state-sum invariant of singular links using $3$-cocycles.  We also show that singular
shadow $3$-cocycles arising from shadow colorings are exactly the cocycles of
this theory that satisfy an $\Omega5$-compatibility condition.  In Section~\ref{Sec8} we introduce, for the first time, a singrack and singquandle homology and cohomology by explicitly defining the chain complex and the differentials.  In Section~\ref{Sec9} we study extensions of
singquandles by quandle modules and dynamical cocycles.  We also provide explicit examples of pairs of singular knots which are not distinguished by the number of colorings, but are distinguished by the cocycle invariants.  Throughout the article, we pose several open questions.

\bigskip
\bigskip

\section{Basics of racks and quandles}\label{sec-prelim}


We start by reviewing the necessary material about racks and quandles.  A {\it quandle} is a non-empty set $X$ with a binary operation $(x,y) \mapsto x * y$ satisfying the following three axioms:
\begin{enumerate}
\item[Q1:] $x*x=x$ for all $x \in X$,
\item[Q2:] For any $x,y \in X$ there exists a unique $z \in X$ such that $x=z*y$,
\item[Q3:] $(x*y)*z=(x*z) * (y*z)$ for all $x,y,z \in X$.
\end{enumerate}

An algebraic system satisfying only axioms Q2 and Q3  is called a {\it rack}. Many interesting examples of quandles come from groups. We give a few examples below.
\par

\begin{itemize}
\item
If $G$ is a group, then the binary operation $a*b= b^{-1} a b$ makes $G$ into a quandle, $\Conj(G)$, called the {\it conjugation quandle} of $G$.

\item
A group $G$ with the binary operation $a*b= b a^{-1} b$ makes $G$ into a quandle $\Core(G)$ called the {\it core quandle} of $G$. In particular, if $G= \mathbb{Z}_n$, the cyclic group of order $n$, then it is called the {\it dihedral quandle} and denoted by $\R_n$.

\item
A {\it generalized Alexander quandle} is defined as a pair $(G, \phi)$ where $G$ is a group, $\phi \in \Aut(G)$, and the quandle operation is given by $a * b = \phi(ab^{-1})b$.  If  $G$ is abelian this is called an Alexander quandle.
\end{itemize}
\medskip

Any non-empty set  $X$ with the operation $x*y=x$ for all $x, y \in X$ is called {\it trivial} quandle and will be denoted by $Tr(X)$.  Unlike groups, a trivial quandle can have arbitrary number of elements.  We denote the $n$-element trivial quandle by $Tr_n$.
\medskip

From the axiom Q2 follows that we can define an operation $\bar{*}$, which is inverse to $*$. If $x=z*y$, then we can put $z = x \bar{*} y$. These two operations are connected by the following axiom.

Q2$'$: For any $x,y \in X$ holds $(x * y) \bar{*} y = (x \bar{*} y) * y = x$.

\medskip

Notice that the axioms Q2 and Q3 are equivalent to the map $S_x \colon X \to X$ given by $$S_x(y)=y*x$$ being an automorphism of $X$ for each $x \in X$. These automorphisms are called {\it inner automorphisms}, and the group generated by all such automorphisms is denoted by $\Inn(X)$. A quandle is said to be {\it connected}  if it admits a transitive action by its group of inner automorphisms. For example, dihedral quandles of odd order are connected, whereas those of even order are disconnected. A quandle $X$ is called {\it involutory} if $S_x^2 = \id_X$ for each $x \in X$. For example, all core quandles are involutory.  A quandle (resp. rack) $X$ is called {\it commutative} if $x * y = y * x$ for all $x, y \in X$. The dihedral quandle $\R_3$ is commutative and no trivial quandle with more than one element is commutative.
\par


\section{Singular braids and singular links}\label{Sec3}

In this subsection we give a definition of singular braids and singular links.\\
{\it The Baez--Birman monoid}
\cite{Baez, Bir} or {\it the singular braid monoid} $SM_n$ is generated
(as a monoid) by the elements $\sigma_i$, $\sigma_i^{-1}$,
and $\tau_i$, where $i = 1, 2, \ldots, n-1$.
The elements $\sigma_i,$ $\sigma_i^{-1}$  generate the braid group
$B_n$. The generators $\tau_i$  satisfy the defining relations
\begin{equation}
\tau_i \, \tau_j = \tau_j \, \tau_i, ~~~|i - j| \geq 2, \label{eq12}
\end{equation}
and the mixed  relations:
\begin{equation}
\tau_{i} \, \sigma_{j} = \sigma_{j} \, \tau_{i}, ~~~|i - j| \geq 2, \label{eq13}
\end{equation}
\begin{equation}
\tau_{i}  \, \sigma_{i} = \sigma_{i} \, \tau_{i},~~~ i=1,2,\ldots,n-1,  \label{eq14}
\end{equation}
\begin{equation}
\sigma_{i} \, \sigma_{i+1} \, \tau_i = \tau_{i+1} \, \sigma_{i}  \, \sigma_{i+1},~~~ i=1,2,\ldots,n-2,
 \label{eq15}
 \end{equation}
 \begin{equation}
\sigma_{i+1}  \, \sigma_{i} \, \tau_{i+1} = \tau_{i} \,
\sigma_{i+1} \, \sigma_{i}, ~~~ i=1,2,\ldots,n-2.
 \label{eq16}
\end{equation}
It is proved by R. Fenn, E. Keyman and C. Rourke \cite{FKR} that the Baez-Birman monoid $SM_n$  is embedded into a group $SB_n$  which they call the  {\it singular braid group}.

The following figure shows the rules of colorings at crossings of a diagram of a singular link.

\begin{figure}[htbp]
    \centering
    \includegraphics[scale=0.8]{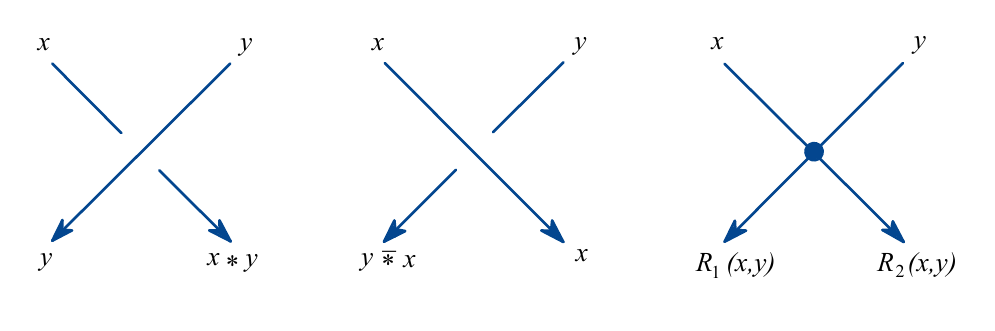}
    \vspace{.2in}
    \caption{Colorings of classical and singular crossings}
    \label{Crossings}
\end{figure}

 \subsection{Singular links and singquandles}

The authors of \cite{BEHY} gave a generating set of generalized Reidemeister moves for oriented singular links.  They showed that the number of colorings of an oriented singular link by a finite singquandle is an invariant, and used it to distinguish several singular links.

\begin{figure}[htbp]
    \centering
    \includegraphics[scale=0.7]{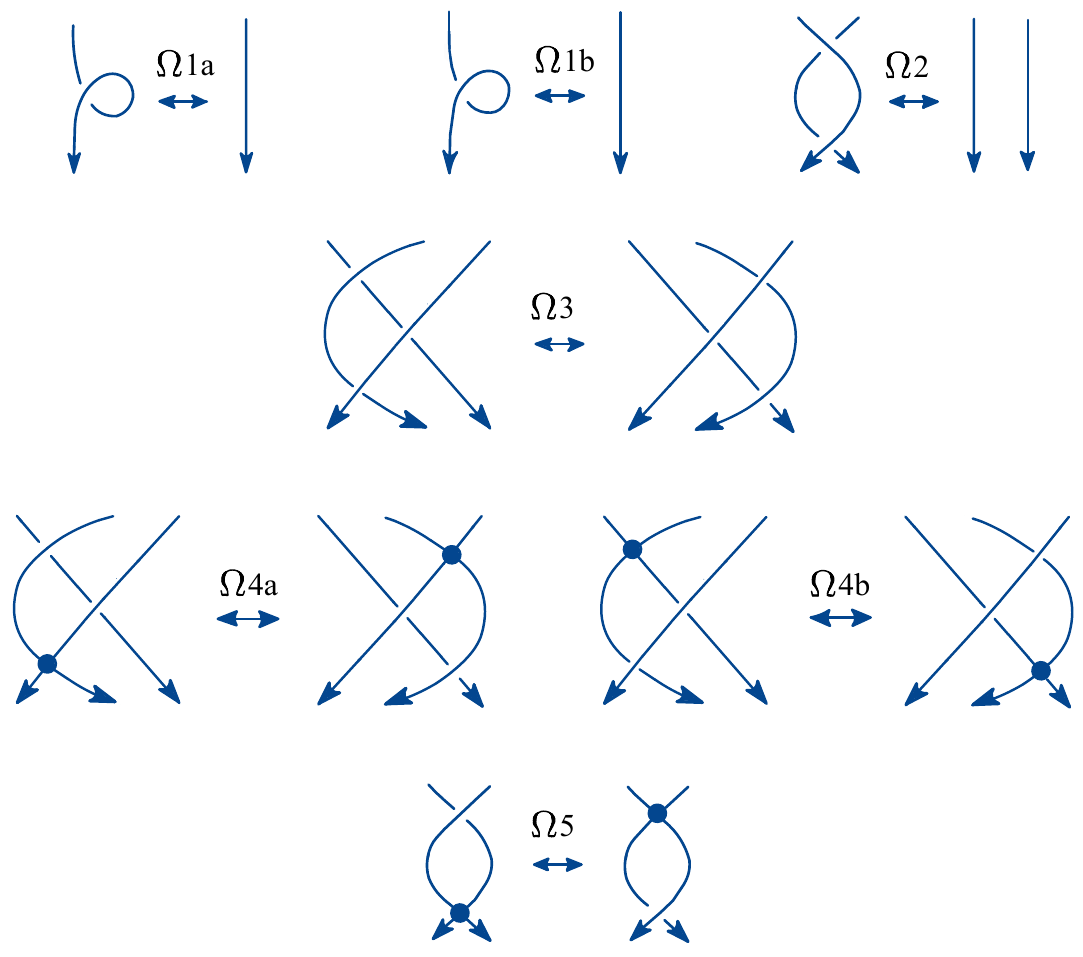}
    \vspace{.2in}
    \caption{Classical and singular Reidemeister moves}
    \label{ReidMove}
\end{figure}

Now we call some definitions and facts from \cite{BEHY}.
An $n$-component singular link in $\mathbb{R}^3$ is the image of a smooth immersion of $n$ circles in
$\mathbb{R}^3$ that has finitely many double points, called singular points.
An orientation of each circle induces an orientation on each component of the link, which gives an oriented singular link. In this paper, we assume that all singular links are oriented unless otherwise specified. Furthermore, we work with singular link projections, or diagrams, which are projections of the singular link onto the plane in which the over/under information at each classical crossing is preserved by leaving a small break in the lower strand. Two oriented singular link diagrams are equivalent if and only if one can be obtained from the other by a finite sequence of singular Reidemeister moves (see Fig. \ref{ReidMove})  It is need to remark that in \cite{BEHY} were used other notations for singular Reidemeister moves.

In the case of classical knot theory, the axiomatization of the Reidemeister
moves gives rise to the definition of a quandle. For the studying of  singular oriented knots and
links in \cite{BEHY} was generalized the structure of quandles and were introduced
 oriented singquandle (see the definition below). In the present paper we are considering only oriented links and will say singquandle instead oriented singquandle.
The axioms of  singquandles will be constructed using a generating set of Reidemeister moves on oriented singular links (see Fig. \ref{ReidMove}).
A semiarc in a singular link diagram $D$ is an edge between vertices in the link diagram $D$ considered as a 4-valent graph.

To define a singular quandle, it is find  the axioms that the binary operations $R_1$ and $R_2$
in Figure~\ref{Crossings}
should satisfy.  Using the  set of singular Reidemeister moves, the singquandle axioms
can be derived easily.

\bigskip


\section{Constructions of  singquandles} \label{Sec4}

   First, we recall the definition of singquandle from \cite{BEHY}. For involutory quandles, this construction was considered in \cite{CEHN}.

\begin{definition}\cite{BEHY} \label{oriented SingQdle}
	Let $(X, *)$ be a quandle.  Let $R_1$ and $R_2$ be two maps from $X \times X$ to $X$.  The triple $(X, *, R_1, R_2)$ is called a {\it singquandle} if the following axioms are satisfied
	\begin{eqnarray}
		R_1(x\bar{*}y,z)*y&=&R_1(x,z*y) \;\;\;\text{coming from $\Omega$4a} \label{eq1}\\
		R_2(x\bar{*}y, z) & =&  R_2(x,z*y)\bar{*}y \;\;\;\text{coming from $\Omega$4a}\label{eq2}\\
	      (y\bar{*}R_1(x,z))*x   &=& (y*R_2(x,z))\bar{*}z \;\;\;\text{coming from $\Omega$4b } \label{eq3} \\
R_2(x,y)&=&R_1(y,x*y)  \;\;\;\text{coming from $\Omega$5} \label{eq4}\\
R_1(x,y)*R_2(x,y)&=&R_2(y,x*y)  \;\;\;\text{coming from $\Omega$5}  \label{eq5}	
\end{eqnarray}
\end{definition}

Here are some examples (see  \cite{BEHY}).
\begin{example}\label{Linear}
 Let $m$ be a positive integer, let $\alpha$ be an invertible element in $\mathbb{Z}_m$ and let $\beta, \gamma \in \mathbb{Z}_m$, such that $(1-\alpha)(1-\beta- \gamma)=0$.  Then the binary operations $x*y = \alpha x+(1-\alpha)y$, $ R_1(x,y) = \beta x + \gamma y$ and $R_2(x,y)= \alpha \gamma x + [\beta+ \gamma (1 - \alpha)]y $ make the quadruple $(\mathbb{Z}_m,*, R_1,R_2)$ into a singquandle.  A more specific example is obtained by taking $X= \mathbb{Z}_{12}$, $x*y= 5x-4y = x \bar{*} y$, $R_1(x,y) = -3 x +  y$, and $R_2(x,y)= 5x-7y$.
\end{example}

\begin{example}\label{Groupcase}
	Let $X=G$ be a non-abelian group.  The conjugation operation $x*y=y^{-1}xy$ makes $G$ into a quandle.  The following is a list of singquandles on $X$, where for all $x, y \in G$ the maps $R_1$ and $R_2$ are given by:
	\begin{enumerate}
\item  $R_1(x,y)=x$ and $R_2(x, y)=y$.
        \item  $R_1(x,y)=xyxy^{-1}x^{-1}$ and $R_2(x, y)=xyx^{-1}$.
        \item  $R_1(x,y)=y^{-1}xy$ and $R_2(x, y)=y^{-1}x^{-1}yxy$.
          \item  $R_1(x,y)=xy^{-1}x^{-1}yx,$ and $R_2(x, y)=x^{-1}y^{-1}xy^2$.
\item  $R_1(x,y)=y(x^{-1}y)^n$ and $R_2(x, y)=(y^{-1}x)^{n+1}y$, where $n \geq 1$.
\end{enumerate}
 \end{example}

The definition above of singquandle uses the quandle operation $*$ and its inverse $\bar{*}$. We formulate in the following proposition an equivalent definition that uses only the operation $*$.

\begin{proposition} \label{Pro}
	Let $(X, *)$ be a quandle.  Let $R_1$ and $R_2$ be two maps from $X \times X$ to $X$.  The quadruple $(X, *, R_1, R_2)$ is  a singquandle if the following axioms are satisfied
	\begin{eqnarray}
		R_1(x, y)*z&=&R_1(x * z, y*z), \label{eq11}\\
		R_2(x, y)*z&=&R_2(x * z, y*z),  \label{eq21}\\
	      (x * y) * z   &=& (x*R_1(y,z))  * R_2(y, z),  \label{eq31}\\
R_2(x,y)&=&R_1(y,x*y),   \label{eq41}\\
R_1(x,y)*R_2(x,y)&=&R_2(y,x*y).  \label{eq51}
\end{eqnarray}
\end{proposition}

\begin{proof}
1) Consider the axiom (\ref{eq1}):
$$
R_1(x\bar{*}y,z)*y = R_1(x,z*y).
$$
If we put $t = x \bar{*} y$, then $x = t * y$ and we get
$$
R_1(t, z)*y = R_1(t*y, z*y),
$$
which is axiom (\ref{eq11}).

2) Consider the axiom (\ref{eq2}). If we multiply both sides on $y$ and put $t = x \bar{*} y$, then, as in 1), we get the axiom (\ref{eq21}).

3) Consider the axiom (\ref{eq3}):
$$
      (y\bar{*}R_1(x,z))*x  =  (y*R_2(x,z))\bar{*}z .
$$
If we put $t = y\bar{*}R_1(x,z)$, then $y = t * R_1(x, z)$ and we get
$$
(t * x) * z = ( t * R_1(x, z) * R_2(x, z),
$$
which is axiom (\ref{eq31}).

4) The axioms (\ref{eq41}) and (\ref{eq51}) have the needed form.
\end{proof}


{\bf Singquandle as a 3--groupoid.}
A 3--groupoid is a non-empty set with three binary algebraic operations. Let $(X; *, R_1, R_2 )$ be a singquandle. If we define binary operations on $X$ by the formulas
$$
x \circ_1 y = R_1(x, y),~~x \circ_2 y = R_2(x, y),
$$
then the singquandle $(X; *, R_1, R_2 )$ is a 3--groupoid $(X; *, \circ_1, \circ_2 )$ and we can give  another definition of a singquandle.

\begin{definition} \label{SingQdle}
	Let $(X, *)$ be a quandle.  Let $\circ_1, \circ_2 \colon X \times X \to X$ be two binary algebraic operations on $X$.  The 3-groupoid $(X; *, \circ_1, \circ_2 )$ is called a   singquandle if the following axioms are satisfied
	\begin{eqnarray}
		(x \circ_1 y)*z&=&(x * z) \circ_1 (y*z), \label{eq12}\\
		(x \circ_2 y)*z&=&(x * z) \circ_2 (y*z), \label{eq22}\\
	      (x * y) * z   &=& (x*(y \circ_1 z))  * (y \circ_2 z),  \label{eq32}\\
x \circ_2 y &=&y \circ_1 (x*y),   \label{eq42}\\
(x \circ_1 y) * (x \circ_2 y)&=&y \circ_2 (x*y).  \label{eq52}	
\end{eqnarray}
\end{definition}

Let $(X; *, \circ_1, \circ_2 )$ be a singquandle. We can  define two binary operations $*_1, *_2 \colon X \times X \to X$ by the rules
$$
x *_1 y =  (x  \circ_1 y) * y, ~~x *_2 y =  (x  \circ_2 y) * y.
$$
In \cite{BF} the authors defined compositions of quandle structures and gave conditions under which these compositions give quandle structures. We can define  compositions   $ \circ_1 * $ and $\circ_1 *$ by the rules
$$
x ( \circ_1 * ) y = (x  \circ_1 y) * y,~~x ( \circ_2 * ) y = (x  \circ_2 y) * y.
$$
These operations satisfy distributivity axioms (\ref{eq12}) and (\ref{eq22}). It is natural to formulate

\begin{question}
Under which conditions $(X, *_1)$ and  $(X, *_2)$ are quandles?
\end{question}

Using the axiom (\ref{eq41}), we can get rid of $R_2$ (since it is obtained from $*$ and $R_1$).  We then get

\begin{corollary} \label{oneMap}
	Let $(X, *)$ be a quandle.  Let $R_1$  be a map from $X \times X$ to $X$.  The quadruple $(X, *, R_1, R_2)$, with $ R_2(x,y)=R_1(y,x*y)$,
	 is  a singquandle if the following axioms are satisfied
	\begin{eqnarray}
		R_1(x, y)*z&=&R_1(x * z, y*z), \label{seq12}\\
		R_1(y, x * y)*z&=&R_1(y * z, (x * z) * (y * z)),  \label{seq22}\\
	      (x * y) * z   &=& (x*R_1(y,z))  * R_1(z, y * z),  \label{seq32}\\
R_1(x,y)*R_1(y, x * y)&=&R_1(x * y, y * (x*y)).  \label{seq52}
\end{eqnarray}
\end{corollary}

\begin{remark}
From (\ref{eq42}) follows that we can remove the operation $\circ_2$ and consider any singquandle as a 2--groupoid.
\end{remark}

If we put $R_1(x, y) = x \circ y$ as a new binary operation, we obtain the following corollary.

\begin{corollary}
	Let $(X, *)$ be a quandle.  Let  $ \circ \colon X \times X \to X$ be  an algebraic operation.  The bi-groupoid  $(X, *, \circ)$ is  a singquandle if the following axioms are satisfied
	\begin{eqnarray}
	(x \circ y)*z&=&(x * z) \circ (y*z), \label{eq13}\\
	(y \circ (x * y)) * z&=&(y * z) \circ ((x * z) * (y * z)),  \label{eq23}\\
	      (x * y) * z   &=& (x * (y \circ z))  * (z \circ (y * z)),  \label{eq33}\\
(x \circ y) * (y \circ (x * y))&=&(x * y) \circ (y * (x*y)).  \label{eq53}
\end{eqnarray}
\end{corollary}

\begin{lemma}
The axiom (\ref{eq23}) follows from axiom (\ref{eq13}).
\end{lemma}

\begin{proof}
Using the third quandle axiom, we can rewrite (\ref{eq23}) in the form
$$
(y \circ (x * y)) * z = (y * z) \circ ((x * y) *  z).
$$
If we put $t = x * y$, we get  (\ref{eq13}).
\end{proof}

For construction of singquandles let us give the following definition.

\begin{definition}
Let $G$ be an arbitrary group. A singquandle $(G, *, R_1, R_2)$ is said to be a {\it verbal singquandle}, if there are three group theoretical words
$$
w_0 = w_0 (a, b),~~w_1 = w_1 (a, b),~~w_2 = w_2 (a, b),
$$
 in the alphabet $\{ a^{\pm 1}, b^{\pm 1} \}$ such that
 $$
 x * y = w_0 (x, y),~~R_1(x, y) = w_1 (x, y),~~R_2(x, y) = w_2 (x, y)
 $$
 for all $x, y \in G$.
\end{definition}

From this definition follows that if $(X, *, R_1, R_2)$ is a verbal  singquandle, then $(X, *)$ is a verbal  quandle. In \cite{BNS} the authors introduced and classified verbal  quandles.
In particular, the trivial quandle $Tr(G)$, the conjugation quandle $Conj(G)$, and the core quandle $Core(G)$ are verbal quandles. For $Tr(G)$ we have $w_0(a, b) = a$. For $Conj(G)$ we have $w_0(a, b) = b^{-1} a b$. For $Core(G)$ we have $w_0(a, b) = b a^{-1} b$. We want to construct on $Tr(G)$, on  $Conj(G)$, and on  $Core(G)$ verbal singquandles.



\subsection{Trivial quandles}
Let us consider a trivial  quandle $Tr(G)$. It is easy to see that in the trivial quandle Corollary \ref{oneMap} holds for any $R_1$ and we have

\begin{proposition}
Let $G$ be a group, and $(Tr(G), *, R_1, R_2)$ be a  singquandle  with the maps $R_1, R_2 \colon G \times G \to G$. Then $(Tr(G), *, R_1, R_2)$ is a verbal singquandle if and only if
$$
R_1(x, y) = w (x, y),~~R_2(x, y) = R_1(y, x),~~~x, y \in G,
$$
for arbitrary group theoretical word $w(a, b)$ in the alphabet $\{ a^{\pm 1}, b^{\pm 1} \}$.
\end{proposition}

\subsection{Conjugacy quandles}
Let us consider a conjugation quandle $Conj(G)$.

\begin{theorem}
Let $G$ be a group, and $(Conj(G), *, R_1, R_2)$ be a  singquandle. 
 Then $(Conj(G), *, R_1, R_2)$ is a verbal singquandle if and only if for some group theoretical word
$$
w(a, b) = a^{1-\beta_k} b^{\beta_1} a^{-\beta_k} b^{\beta_2} \ldots a^{-\beta_1} b^{\beta_k},~~~\beta_i \in \mathbb{Z},~~\beta_1 \beta_2 \ldots \beta_{k-1} \not= 0,
$$
in the alphabet $\{ a^{\pm 1}, b^{\pm 1} \}$ for some natural $k$, the following hold:
$$
R_1(x, y) = w (x, y),~~R_2(x, y) =  y^{-1} R_1(y, x) y,
$$
for any $x, y \in G$.
\end{theorem}

\begin{proof}
Let $(Conj(G), *)$ be a conjugation quandle. It is easy to see that if we take $R_1$ and $R_2$ as in the theorem, then $(Conj(G), *, R_1, R_2)$ is a verbal singquandle.

To prove that any verbal singquandle has the form given in the theorem, we will use Corollary \ref{oneMap}. Any group theoretical word in the alphabet $\{ a^{\pm 1}, b^{\pm 1} \}$
has a form
$$
w(a, b) = a^{\alpha_1} b^{\beta_1} a^{\alpha_2} b^{\beta_2} \ldots a^{\alpha_k} b^{\beta_k},~~~\alpha_i, \beta_i \in \mathbb{Z},
$$
for some natural $k$. We will find conditions under which the map $R_1 \colon G \times G \to G$,
$$
R_1(x, y) = w(x, y), ~~x, y \in G,
$$
satisfies the  axioms of Corollary \ref{oneMap}.

Axiom (\ref{seq12}) can be written in the form
$$
R_1(x, y)^z =  R_1(x^z, y^z)
$$
and evidently holds for any word $w(a, b)$.

Axiom (\ref{seq22}) has a form
$$
		R_1(y, x^y)^z=R_1(y^z, x^{y z}),
$$
and evidently holds for any word $w(a, b)$.

The axiom (\ref{seq32}) has the  form
$$
	      x^{y z} =  x^{R_1(y,z) R_1(z, y^z)}.
$$
Conjugating both sides by $z^{-1} y^{-1}$, we get
$$
	      x =  x^{R_1(y,z) R_1(z, y^z) z^{-1} y^{-1}}.
$$
The axiom  (\ref{seq32}) must hold in any group $G$, in particular in free non-abelian group. In this group two elements commute if they are power of one element. Hence,
$$
R_1(y,z) R_1(z, y^z) z^{-1} y^{-1} = x^m
$$
for some integer $m$. But the left hand side does not depend on $x$. Hence, $m = 0$ and we have
$$
R_1(y, z) z^{-1}  R_1(z, y)  y^{-1} = 1.
$$
This equation is equivalent to
$$
R_1(x, y)  = x (R_1(y, x))^{-1} y.
$$

We assume that the word $w(a,b)$ is reduced meaning that all $\alpha_i$ for $2\leq i \leq k$ and all $\beta_j$ for $1\leq j \leq k-1$ are non-zero integers, but
$\alpha_1$ or $\beta_1$ or both of them can be zero. We will consider all these possibilities.

{\it Case 1:} $\alpha_1 \not=0$ and $\beta_k \not=0$. Then
$$
R_1(x, y)  = x^{\alpha_1} y^{\beta_1} x^{\alpha_2} y^{\beta_2} \ldots x^{\alpha_k} y^{\beta_k},
$$
$$
 (R_1(y, x))^{-1}  = x^{-\beta_k} y^{-\alpha_k} x^{-\beta_{k-1}} y^{-\alpha_{k-1}}  \ldots x^{-\beta_1} y^{-\alpha_1},
$$
and we have the equality
$$
 x^{\alpha_1} y^{\beta_1} x^{\alpha_2} y^{\beta_2} \ldots x^{\alpha_k} y^{\beta_k}
  = x^{1-\beta_k} y^{-\alpha_k} x^{\beta_{k-1}} y^{-\alpha_{k-1}}  \ldots x^{-\beta_1} y^{-\alpha_k + 1}.
$$
From this equality we obtain
$$
R_1(x, y) = x^{1-\beta_k} y^{\beta_1} x^{-\beta_{k-1}} y^{\beta_2} \ldots x^{-\beta_1} y^{\beta_k},
$$
where all  $\beta_i$ ate non-zero integers.

{\it Case 2:} $\alpha_1 =0$ and $\beta_k \not=0$. Then
$$
R_1(x, y)  = y^{\beta_1} x^{\alpha_2} y^{\beta_2} \ldots x^{\alpha_k} y^{\beta_k},
$$
$$
 (R_1(y, x))^{-1}  = x^{-\beta_k} y^{-\alpha_k} x^{-\beta_{k-1}} y^{-\alpha_{k-1}}  \ldots y^{-\alpha_{2}} x^{-\beta_1},
$$
and we have the equation
$$
 y^{\beta_1} x^{\alpha_2} y^{\beta_2} \ldots x^{\alpha_k} y^{\beta_k}
  = x^{1-\beta_k} y^{-\alpha_k} x^{-\beta_{k-1}} y^{-\alpha_{k-1}}  \ldots y^{-\alpha_{2}} x^{-\beta_1} y.
$$
From this equality we get
$$
R_1(x, y) =  y^{\beta_1} x^{-\beta_{k-1}} y^{\beta_2} x^{-\beta_{k-2}} \ldots y^{\beta_{k-1}} x^{-\beta_1} y,
$$
where all  $\beta_i$ are non-zero integers.

{\it Case 3:} $\alpha_1 \not=0$ and $\beta_k = 0$. Then
$$
R_1(x, y)  =  x^{\alpha_1} y^{\beta_1} x^{\alpha_2} y^{\beta_2} \ldots x^{\alpha_{k-1}} y^{\beta_{k-1}} x^{\alpha_{k}},
$$
$$
 (R_1(y, x))^{-1}  = y^{-\alpha_k} x^{-\beta_{k-1}} y^{-\alpha_{k-1}}  \ldots y^{-\alpha_{2}} x^{-\beta_{1}} y^{-\alpha_{1}},
$$
and we have the equation
$$
x^{\alpha_1} y^{\beta_1} x^{\alpha_2} y^{\beta_2} \ldots x^{\alpha_{k-1}} y^{\beta_{k-1}} x^{\alpha_{k}}
  = x y^{-\alpha_k} x^{-\beta_{k-1}} y^{-\alpha_{k-1}} \ldots  y^{-\alpha_{2}} x^{-\beta_{1}} y^{-\alpha_{1}+1}.
$$
From this equality we obtain
$$
R_1(x, y) =  x y^{\beta_1} x^{-\beta_{k-1}} y^{\beta_2} x^{-\beta_{k-2}} \ldots  x^{-\beta_{2}}  y^{\beta_{k-1}} x^{-\beta_1},
$$
where all  $\beta_i$ ate non-zero integers.

{\it Case 4:} $\alpha_1 =0$ and $\beta_k = 0$. Then
$$
R_1(x, y)  =  y^{\beta_1} x^{\alpha_2} y^{\beta_2} \ldots x^{\alpha_{k-1}} y^{\beta_{k-1}} x^{\alpha_{k}},
$$
$$
 (R_1(y, x))^{-1}  = y^{-\alpha_k} x^{-\beta_{k-1}} y^{-\alpha_{k-1}}  \ldots  x^{-\beta_{2}} y^{-\alpha_{2}} x^{-\beta_{1}},
$$
and we have the equation
$$
 y^{\beta_1} x^{\alpha_2} y^{\beta_2} \ldots x^{\alpha_{k-1}} y^{\beta_{k-1}} x^{\alpha_{k}}
  = x y^{-\alpha_k} x^{-\beta_{k-1}} y^{-\alpha_{k-1}} \ldots  x^{-\beta_{2}} y^{-\alpha_{2}} x^{-\beta_{1}} y.
$$
Since $\beta_1 \not=  0$ and $\alpha_k  \not=  0$, we see that this equality is not possible.

Let us show that the axiom  (\ref{seq52}) follows from the axiom (\ref{seq32}) if the quandle $(X, *)$ is a conjugation quandle $(Conj(G), *)$. Indeed, in this case, axiom (\ref{seq52}) has the form
$$
\left( R_1(y, x^y)\right)^{-1} R_1(x, y) R_1(y, x^y) = R_1(x^y, y^{xy}).
$$
Conjugating both sides by $y^{-1}$, we get
$$
\left( R_1(y, x)\right)^{-1} R_1(x^{y^{-1}}, y) R_1(y, x) = R_1(x, y^{x}),
$$
which is equivalent to
$$
y R_1(x, y) y^{-1} R_1(y, x) = R_1(y, x) x^{-1} R_1(x, y) x.
$$
If we multiply both sides to $y^{-1}$ from the left and take the inverse, we get
$$
\left( R_1(y, x)\right)^{-1} y \left( R_1(x, y)\right)^{-1} = x^{-1} \left( R_1(x, y)\right)^{-1}  x \left( R_1(y, x)\right)^{-1} y.
$$
By (\ref{seq32})
$$
x \left( R_1(y, x)\right)^{-1} y = R_1(x, y)
$$
and the previous equation has the form
$$
\left( R_1(y, x)\right)^{-1} y \left( R_1(x, y)\right)^{-1} = x^{-1},
$$
which is equivalent to
$$
x \left( R_1(y, x)\right)^{-1} y = R_1(x, y),
$$
but it is exactly the axiom  (\ref{seq32}).

From Cases 1 to 3, it  follows that $w(a,b)$ can take  one of the following forms:
$$
w(a, b) = a^{1-\beta_k} b^{\beta_1} a^{-\beta_{k-1}} b^{\beta_2} \ldots a^{-\beta_1} b^{\beta_k},
$$
$$
w(a, b) =  b^{\beta_1} a^{-\beta_{k-1}} b^{\beta_2} a^{-\beta_{k-2}} \ldots b^{\beta_{k-1}} a^{-\beta_1} b,
$$
$$
w(a, b) =  a b^{\beta_1} a^{-\beta_{k-1}} b^{\beta_2} a^{-\beta_{k-2}} \ldots  a^{-\beta_{2}}  b^{\beta_{k-1}} a^{-\beta_1},
$$
where all  $\beta_i$ are non-zero integers. All of these forms can easily be written as the word from the theorem.
\end{proof}

\begin{remark}
One can check that all singquandles from Example \ref{Groupcase} have the form from this theorem.
\end{remark}

\subsection{Core quandles}

The next proposition gives a possibility to construct singquandles on core quandles.

\begin{proposition}
A quadruple $(Core(G), *, R_1, R_2)$  is a verbal singquandle for any group $G$ if and only if the maps $R_1, R_2 \colon G \times G \to G$ are defined by the rule
$$
R_1(x, y) =  w(x, y),~~R_2(x, y) =  w(x, yx^{-1} y),
$$
where $w(a, b) = b$.
\end{proposition}

\begin{proof}
It is easy to see that if we take $R_1$ and $R_2$ as in the theorem, then  the quadruple $(Core(G), *, R_1, R_2)$  is a verbal singquandle.

 Proof of the converse: we will use Corollary \ref{oneMap}. For a core quandle axiom  (\ref{seq32}) has the form
$$
z y^{-1}x y^{-1} z = R_1(z, z y^{-1} z) \left(R_1(y, z)\right)^{-1} x \left(R_1(y, z) \right)^{-1} R_1(z, z y^{-1} z).
$$
Since $G$ is arbitrary group, in particular, a  free non-abelian, then
$$
\begin{cases}
z y^{-1} = R_1(z, z y^{-1} z) \left(R_1(y, z)\right)^{-1}, & \\
y^{-1} z =  \left(R_1(y, z)\right)^{-1} R_1(z, z y^{-1} z). &
\end{cases}
$$
From the first equation we obtain
$$
R_1(z, z y^{-1} z) = z y^{-1} R_1(y, z).
$$
Putting this expression into the second equation gives
 $$
 [z^{-1} R_1(y, z), z^{-1} y] = 1.
 $$
 In the free group with the free generators $y$ and $z$ it is possible if and only if $R_1(y, z) = z (z^{-1} y)^k$ for some integer $k$.

 Hence,
 $$
R_1(x, y) = y (y^{-1} x)^k.
 $$

In $Core(G)$ the axiom (\ref{seq12}) has the form
$$
z \left(R_1(x, y)\right)^{-1} z = R_1(z x^{-1} z, z y^{-1} z).
$$
Taking into account the expression for $R_1$, we get
$$
z(x^{-1} y)^k y^{-1} z = (z y^{-1} z) (z y z^2 x^{-1} z)^k.
$$
In a free group with free generators $x, y, z$ this equality holds if and only if $k=0$. This means that $R_1(x, y) = y$ and $w(a, b) = b$.

\end{proof}

\subsection{Free involutory quandles}

Let $F_2 = \langle a, b \rangle$ be a free 2-generated group. In the core quandle $Core(F_2)$ define $\langle a, b \rangle_{\mathcal{Q}}$, the subquandle  generated by $a$ and $b$. Since $Core(F_2)$ is involutory, then $\langle a, b \rangle_{\mathcal{Q}}$ is also involutory. Let
$$
D_{\infty} = 	\langle u, v ~|~u^2 = v^2 =1 \rangle
$$
be the  infinite dihedral group.  Then we have the following proposition.

\begin{proposition} \label{IFQ}
A 2-generated  free involutory quandle $IFQ_2$ is isomorphic to $\langle a, b \rangle_{\mathcal{Q}}$, which is isomorphic to $\rm{Core(D_{\infty}) }$.
\end{proposition}

\begin{proof}
One can check that  any element of $\langle a, b \rangle_{\mathcal{Q}}$ has one of the following forms
	\begin{eqnarray}
a_{2k} &=& (\ldots((a * \underbrace{b) *a) * \ldots ) * a}_{2k} = (a b^{-1})^{2k} a,\\
a_{2k+1} &=& (\ldots((a * \underbrace{b) *a) * \ldots ) * b}_{2k+1} = (b a^{-1})^{2k+1} b,\\
b_{2k} &=& (\ldots((b * \underbrace{a) *b) * \ldots ) * b}_{2k} = (b a^{-1})^{2k} b,\\
b_{2k+1} &=& (\ldots((b * \underbrace{a) *b) * \ldots ) * a}_{2k+1} = (a b^{-1})^{2k+1} a,
	\end{eqnarray}
	for some $k \in \mathbb{N}_0 = \mathbb{N} \cup \{ 0 \}$. One can see  that $IFQ_2$ consists of elements of this kind. Hence, we have an isomorphism $\langle a, b \rangle_{\mathcal{Q}}  \cong IFQ_2$.  On the other hand, there is an isomorphism $\langle a, b \rangle_{\mathcal{Q}} \to \rm{Core(D_{\infty}) } $ which  is defined by the rules: $a \mapsto u$, $b  \mapsto v$.  Hence, $IFQ_2 \cong \rm{Core(D_{\infty}) } $.
\end{proof}
	
There is an automorphism $\sigma \colon Core(F_2) \to Core(F_2)$, $\sigma(a) = b$, $\sigma(b) = a$. From Proposition~\ref{IFQ} follows the following corollary.

\begin{corollary}
In $\langle a, b \rangle_{\mathcal{Q}}$ the map
$$
\sigma(a_l) = b_l,~~\sigma(b_l) = a_l,~~l \in \{ 2k, 2k+1 \}	
$$
defines an automorphism of order 2.
\end{corollary}

\subsection{Core quandles on free group and Palindromes}

Let $F_n = \langle x_1, x_2, \ldots, x_n \rangle$  be a free non-abelian group with a basis $x_1, x_2, \ldots, x_n$.

Let us denote $conqv(x_1, x_2, \ldots, x_n)$ the subquandle of $Conj(F_n)$, which is generated by $x_1, x_2, \ldots, x_n$. As we know, it is the free $n$-generated quandle $FQ_n$, which we can present as the union of conjugacy classes $x_i^{F_n}$, $i = 1, 2, \ldots, n$, of the generators. Using this fact, it is easy to see that any finitely generated subquandle of $Conj(F_n)$ contains only finite number of conjugacy classes of $F_n$.

\begin{definition}
For a reduced word $w = a_1 a_2 \cdots a_k$ in the alphabet $\{ x_1^{\pm 1}, x_2^{\pm 1}, \ldots, x_n^{\pm 1} \}$, define its reversal by
\[
\bar{w} = a_k \cdots a_2 a_1.
\]
A reduced word $w$ is called a {\it palindromic word}, briefly {\it palindrome},  if $w = \bar{w}$. The equality here means   that the words are equal letter by letter.
\end{definition}

\begin{remark}
It is needed to stress that we are considering palindromic words in a free group. If $G$ is a group generated by a set $A$, then the set of palindromic words over the alphabet $A^{\pm 1}$ is not equal to the set of palindromic elements, which are represented in the form   $w = a_1 a_2 \cdots a_k$ for $a_i \in A^{\pm 1}$ and for which holds the equality of elements: $w = \bar{w}$. For example, if $G = \langle a_1, a_2, \ldots, a_n \rangle$ is a free abelian group with a basis $ a_1, a_2, \ldots, a_n$, then the word
$a_1 a_2 \ldots a_n$ is not a palindromic word, but it is a palindromic element since $a_1 a_2 \ldots a_n = \overline{a_1 a_2 \ldots a_n}$ in $G$. Palindromes in free products are studied in \cite{BT},  palindromes in solvable groups are studied in \cite{BG, BG-1, BBG}.
\end{remark}

The following proposition is evident

\begin{proposition}
1) Every palindrome $w \in F_n$ can be written uniquely in one of the forms
\[
w = u\,\bar{u}
\quad \text{or} \quad
w = u\,a\,\bar{u},
\]
where $u$ is a reduced word and $a \in \{  x_1^{\pm 1}, x_2^{\pm 1}, \ldots, x_n^{\pm 1}\}$.

2) A reduced word  $w = w(x_1,\dots,x_n)$  in $F_n$ is a palindrome if and only if it satisfies
\[
w(x_1^{-1},\dots,x_n^{-1}) = w(x_1,\dots,x_n)^{-1}.
\]
\end{proposition}

\begin{remark}
Notice that the set of palindromes in $F_n$ is not a subgroup.
\end{remark}

Let us denote by $corq(x_1^{\pm 1}, x_2^{\pm 1}, \ldots, x_n^{\pm 1})$ 
the subquandle of $Core(F_n)$, which is generated by $x_1^{\pm 1}, x_2^{\pm 1}, \ldots, x_n^{\pm 1}$. This quandle consists of  the following words
$$
\overline{x_{i_1}^{\varepsilon_1} \ldots x_{i_k}^{\varepsilon_k}} \cdot x_{i_0}^{\varepsilon_0} \cdot x_{i_1}^{\varepsilon_1} \ldots x_{i_k}^{\varepsilon_k},~~i_s \not= i_{s+1}, ~0 \leq s <k,~~\varepsilon_j \in \{ \pm 1 \}.
$$

We see that $corq(x_1^{\pm 1}, x_2^{\pm 1}, \ldots, x_n^{\pm 1}) \varsubsetneq \mathcal{P}(F_n) \varsubsetneq F_n$, where $\mathcal{P}(F_n)$ is the set of palindromes in $F_n$.

As we know the product of palindromes in $F_n$ can be non-palindrome, but in Core($F_n$) the product of palindromes in $corq(x_1^{\pm 1}, x_2^{\pm 1}, \ldots, x_n^{\pm 1})$ is a palindrome.

 In \cite{BST} the authors proved that $F_2$ has infinite width with respect to palindromes.  This means that there is no a natural number $N$ such that any element of $F_2$ is a product of $\leq N$ palindromes. Since the number of conjugacy classes of $F_n$ is infinite, we get that $Conj(F_2)$ is not finitely generated. It is natural to formulate the following question.

\begin{question}
Is it true that $Core(F_2)$ is not finitely generated?
\end{question}

We gave a description of elements of subquandle $\langle a, b \rangle_{\mathcal{Q}}$ of $Core(F_2)$ in the proof of Proposition \ref{IFQ}. If we rewrite these elements in different forms, we get
	\begin{eqnarray*}
a_{2k} &=& (a b^{-1})^{k} a (b^{-1} a)^{k},\\
a_{2k+1} &=& b (a^{-1} b)^{k} a^{-1} (b a^{-1})^{k} b,\\
b_{2k} &=&  (b a^{-1})^{k} b (a^{-1} b)^{k},\\
b_{2k+1} &=& a (b^{-1} a)^{k} b^{-1} (a b^{-1})^{k} a,
	\end{eqnarray*}
where $k \in \mathbb{N}_0$. Hence, $\langle a, b \rangle_{\mathcal{Q}}$ consists of palindromes and the product of palindromes in this quandle is a palindrome.

From this, it seems that this provides a bridge between combinatorial group theory, involutive symmetries, and quandle structures.

\begin{question} \label{ques}
\begin{enumerate}

\item   Joyce \cite{Joyce} and Matveev \cite{Matveev} independently introduced the fundamental quandle of a link in a 3-manifold.
If $L$ is a singular link in $S^3$, then one can define a quandle associated with the complement $S^3 \setminus L$. What is relationship between this quandle and our singquandle?  This question was suggested by V. O. Manturov whom we thank.

\item If $G$ is a nilpotent group, what singquandles  can be defined on $G$?

\item Construct explicit knot invariants from palindromic word maps such as knot invariants via state-sum constructions using quandle cocycles.

\item
 Find conditions on $R_1$ and $R_2$ in $Alex(G, \phi)$ under which axioms  (\ref{eq11}--\ref{eq51}) hold.

\item
 Let $(X; *, R_1, R_2 )$ be a singquandle. Let $r \colon X \times X \to  X \times X$, be the map defined by the following rule
$$
r (x, y) = (R_1(x, y), R_2(x, y)).
$$
Find conditions under which $r$ defines a set-theoretical solution for the Yang--Baxter equation.
\end{enumerate}
\end{question}

\section{State-sum invariant of singular links from $2$-cocycles} \label{Sec6}

Let $X$ be a quandle and $D$ be a diagram of a classical knot or  link $L$. Let $\mathcal{A}$ be a set of arcs. Then a coloring of $D$ by the quandle $X$ is a map from $\mathcal{A}$ to $X$ such that at every crossing, the relations in Figure \ref{ReidMove}  hold. Alternatively, it is a homomorphism from the knot quandle of $D$ (see, for example, \cite{BES}) to the quandle $X$. It is well known that   if $X$ is a finite quandle, then the number of
colorings $Col_X (D)$ of a diagram $D$ by a quandle $X$ is a knot invariant.

In \cite{CCE} low dimensional cocycles were introduced.  First we review the two dimensional cocycles.


\noindent
{\bf $2$-Cocycles.}
A function  $\phi \colon X \times X \to A $ is called a quandle 2-cocycle \cite{CENS} if it satisfies the
2-cocycle condition:
$$
\phi(x, y) - \phi(x, z) + \phi(x * y, z) - \phi(x * z, y* z) = 0,~~x, y, z \in X,
$$
and
$$
\phi(x, x) = 0,~~x \in X.
$$
The first condition comes from  Reidemeister  move $\Omega3$ (braid relation $\sigma_1 \sigma_2 \sigma_1 = \sigma_2 \sigma_1 \sigma_2$), the second condition comes from  Reidemeister  moves $\Omega1a$, $\Omega1b$.

Let $X$ be a quandle and  $\phi$ be a 2-cocycle of $X$ with coefficients in an abelian group $A$, written multiplicatively. Let $D$ be a diagram of a link $L$. The state sum of $D$ is given by
\[
\Phi(D)=\sum_{\mathcal C}\prod_{\tau}\phi(x_\tau,y_\tau)^{\varepsilon(\tau)}
\in \mathbb Z[A],
\]
where the sum is taken over all colorings $\mathcal C$ of $D$ by $X$,
the product is taken over all crossings $\tau$ of $D$, $\varepsilon(\tau)$
is the sign of $\tau$, and $x_\tau$, $y_\tau$ are the colors of the
under-arc and the over-arc at $\tau$, with $x_\tau$ chosen so that
the other under-arc is colored $x_\tau\triangleright y_\tau$.



In \cite[Theorem 4.4]{CENS} was proved that if  $\phi$ is a 2-cocycle with coefficients in an abelian group $A$,  then the state sum $\Phi(D)$ is invariant under the three Reidemeister moves, thus it is denoted by $\Phi_{\phi}(L)$.  Moreover, the quandle cocycle invariant is strictly stronger than quandle counting invariants since, contrary to the latter, it can distinguish a knot from its mirror image. See \cite{CJKLS, CKS} and references therein for more details.

\begin{figure}[H]
    \centering
    \includegraphics[scale=0.7]{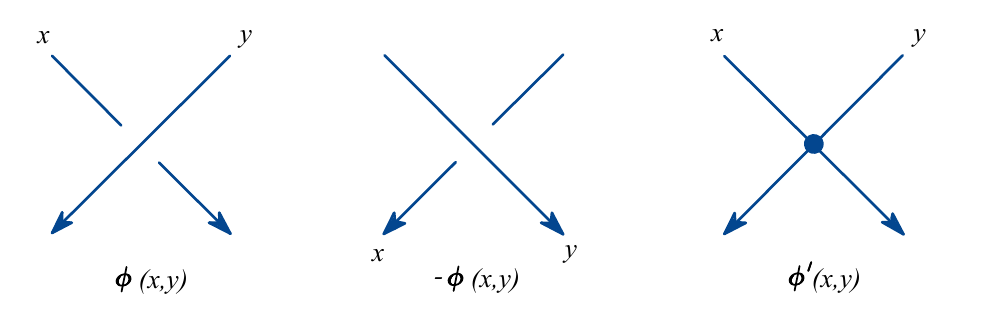}
    \vspace{.2in}
    \caption{Boltzmann Weights at crossings.}
    \label{weights}
\end{figure}

Now, we will extend the definition of 2-cocycle to singular knots and links. To this end, we define a function $\phi^{\prime} \colon X \times X \to A $ that represents the Boltzmann weight at a singular crossing. This is shown in Figure \ref{weights}  (most right).

We will  use the braid relations of the form
$$
\sigma_1 \tau_1 = \tau_1 \sigma_1,~~\sigma_1 \sigma_2 \tau_1 = \tau_2 \sigma_1  \sigma_2,~~\sigma_2 \sigma_1 \tau_2 = \tau_1 \sigma_2  \sigma_1,
$$
as in \cite{ES}. For $\sigma_1 \tau_1 = \tau_1 \sigma_1$ we have two relations for singquandle:
$$
R_1(y, x * y) = R_2 (x, y),~~R_2(y, x*y) = R_1 (x, y) * R_2 (x, y),
$$
and one relation for  2-cocycle
$$
\phi(x, y) + \phi'(y, x * y) = \phi'(x, y) + \phi( R_1(x, y), R_2(x, y)).
$$

For $\sigma_1 \sigma_2 \tau_1 = \tau_2 \sigma_1  \sigma_2$ we have the relation for singquandle:
$$
(x * y) * z = (x * R_1(y, z)) * R_2(y, z)
$$
and relation for singular 2-cocycle
$$
\phi(x, y) + \phi(x*y, z) = \phi(x, R_1(y, z)) + \phi(x* R_1(y, z), R_2(y, z)).
$$

For $\sigma_2 \sigma_1 \tau_2 = \tau_1 \sigma_2  \sigma_1$ we have the relation for singquandle:
$$
R_1(x, y) * z = R_1 (x * z, y * z),~~R_2(x, y) * z = R_2 (x * z, y * z),
$$
and the relation for singular 2-cocycle
$$
\phi'(x, y) + \phi(R_2(x, y), z) + \phi(R_1(x, y), z) = \phi(y, z)  + \phi(x, z) + \phi'( x * z, y * z).
$$

By analogy we can give a definition of 2-cocycle for singular knots.  Let $(X; *, R_1, R_2 )$ be a singquandle.

A pair of functions $\phi, \phi' \colon X \times X \to A $ is called a singquandle 2-cocycle if $\phi$ is a quandle 2-cocycle and for any $x, y, z \in X$ the following conditions hold:
\begin{equation} \label{st}
\phi(x, y) + \phi'(y, x * y) = \phi'(x, y) + \phi(R_1(x, y), R_2(x, y))
\end{equation}
(from $\sigma_1 \tau_1 = \tau_1 \sigma_1$);
\begin{equation} \label{t2}
\phi(x, y) + \phi(x*y, z) = \phi(x, R_1(y, z)) + \phi(x* R_1(y, z), R_2(y, z))
\end{equation}
(from $\sigma_1 \sigma_2 \tau_1 = \tau_2 \sigma_1  \sigma_2$);
\begin{equation} \label{t1}
\phi'(x, y) + \phi(R_2(x, y), z) + \phi(R_1(x, y), z) = \phi(y, z)  + \phi(x, z) + \phi'(x * z, y * z)
\end{equation}
(from $\sigma_2 \sigma_1 \tau_2 = \tau_1 \sigma_2  \sigma_1$).

\begin{remark}
Notice that some equivalent forms of these three equations~(\ref{st}), ~(\ref{t2}) and ~(\ref{t1}) appeared on pages 6 and 7 of \cite{CCEH} and were used to distinguish, for example, the singular granny knot from the singular square knot via the cocycle invariant of singular links.
\end{remark}

\subsection{Connection with quandle 2-cocycles} It is easy to see that there is a homomorphism $SB_n \to B_n$ of the singular braid group $SB_n$ onto the braid group $B_n$, which is defined on the generators by the rules:
$$
\sigma_i \mapsto \sigma_i,~~\tau_i \mapsto \sigma_i,~~i = 1, 2, \ldots, n-1.
$$
Also, there is a map from a singquandle $(X; *, R_1, R_2 )$ to the quandle $(X; *)$, which sends
$$
R_1(x, y) \to y,~~R_2(x, y) \to x * y,~~x, y \in X.
$$
Under this map the condition (\ref{st}) goes to condition
$$
\phi(x, y) + \phi(y, x * y) = \phi(x, y) + \phi(y, x * y),
$$
which holds trivially.  The condition (\ref{t2}) goes to condition
$$
\phi(x, y) + \phi(x*y, z) = \phi(x, z) + \phi(x* z, y * z),
$$
which holds by the definition of 2-cocycle; the condition (\ref{t1}) goes to condition
$$
\phi(x, y) + \phi(x *  y, z) + \phi(y, z) = \phi(y, z)  + \phi(x, z) + \phi(x * z, y * z),
$$
which also holds by the definition of 2-cocycle.

\bigskip


\subsection{Singquandle 2-cocycle invariant}

Let $D$ be a diagram of a singular link $L$.  Assume that $\varphi \colon \mathcal{V} \to A$ is a $2$-cocycle and $\varphi' \colon \mathcal{V'} \to A$ is a singquandle 2-cocycle.
Define
$$
S\Phi_2(D) = \sum_{\mathcal{V}} {\varepsilon} \varphi (x, y) +  \sum_{\mathcal{V'}}  \varphi' (x, y), 
$$
where the first sum is  taken over all classical crossings of $D$, with $\varepsilon$ denoting the sign of the crossing, and the second sum is taken over all singular crossings of $D$.  Using the standard approach, it is easy to prove

\begin{theorem}
The sum $S\Phi_2(D)$ is an invariant of the singular link $L$.
\end{theorem}



\section{State-sum invariant of singular links from $3$-cocycles} \label{Sec7}

The shadow colorings of classical knot diagrams by quandles were defined in \cite{CN}. These notions of
 singquandle shadows were defined in \cite{CCE}.

\begin{figure}[H]
    \centering
    \includegraphics[scale=0.7]{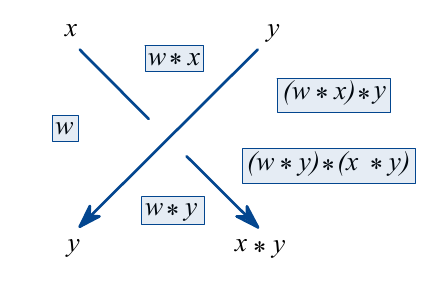}
    \vspace{.2in}
    \caption{Shadow coloring at classical  crossing}
\label{shadowcoloring}
\end{figure}

\begin{figure}[H]
    \centering
    \includegraphics[scale=0.7]{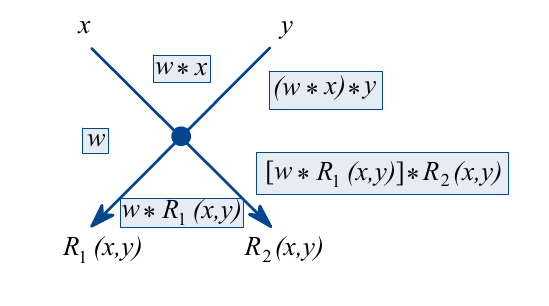}
    \vspace{.2in}
    \caption{Shadow coloring at singular crossing}
 \label{Shadow}
\end{figure}

 Let $(X, *, R_1, R_2)$ be a singquandle. An $X$-set is a set $S$ and a map $\cdot \colon S \times X \to S$ satisfying the following conditions:

(i) For all $x \in X, \cdot x \colon S \to S$ mapping $s$ to $s \cdot x$ is a bijection.

(ii) For all $x_1, x_2 \in X$ and $s \in S$,
$$
(s \cdot x_1) \cdot x_2 = (s \cdot x_2) \cdot (x_1 * x_2),
$$
$$
(s \cdot x_1) \cdot x_2 = (s \cdot R_1(x_1, x_2)) \cdot R_2(x_1, x_2).
$$

 A singquandle shadow or $X$-shadow is the pair of an oriented singquandle $(X, *, R_1, R_2)$ and a $X$-set $(S, \cdot)$, denoted by $(X, S, *, R_1, R_2, \cdot)$
  or simply by $(X, S)$. Let $X'$ be a  subsingquandle of $X$. A subset $T$ of $S$ closed under the action of $X'$ is an subshadow of $(X, S)$,
which is denoted by $(X', T) \subset (X, S)$.

Let $D$ be a diagram of an oriented singular link $L$.  The set of arcs of $D$ is denoted by
$\mathcal{A} = \mathcal{A}(D)$  and the connected regions of $\mathbb{R}^2 \setminus D$ by $\mathcal{R} = \mathcal{R}(D)$.

Let $(X, *, R_1, R_2)$ be an oriented singquandle. An $X$-coloring of $D$ is a map $f \colon \mathcal{A} \to X$ such that at a crossing with $u_1$, $u_2$,
$o_1 \in \mathcal{A}$ and at a singular crossing with $a_1$, $a_2$, $a_3$, $a_4 \in \mathcal{A}$ the following conditions are satisfied,
$$
f(u_2) = f(u_1) * f(o_1),
$$
$$
f(a_3) = R_1(f(a_1), f(a_2)),
$$
$$
f(a_4) = R_2(f(a_1), f(a_2)).
$$

Let $(X, S, *, R_1, R_2, \cdot)$ be a shadow singquandle. An $(X, S)$-coloring of $D$ is a map
$$
f \times \varphi \colon \mathcal{A} \times \mathcal{R} \to  X \times S
$$
satisfying the following conditions,

1) $f$ is an $X$-coloring of $D$.

2) $\varphi (\mathcal{R}) \subset S$.

3) For $a \in  \mathcal{A}$  and $x_1$, $x_2 \in \mathcal{R}$  the following
$$
\varphi(x_1) \cdot f(a) = \varphi(x_2).
$$

We will denote a region coloring by a box around the shadow element and we will denote an
arc coloring by an element of a singquandle without a box.

Let $L$ be singular link diagram and $(X, S)$ is a singquandle shadow. The shadow counting invariant, $|Col_{(X,S)}(L)|$, is the number of shadow colorings of $L$ by $(X,S)$.

For our purpose we will focus on the case when $S=X$ and the action $x \cdot s=x*s$ for all $x,s \in S=X$.  Now we give the rules of shadow colorings and shadow weights as Figures 4, 5, 6 and 7 show.


\begin{figure}[H] \label{cocyclesingular1}
	\begin{center}
    \includegraphics[scale=0.85]{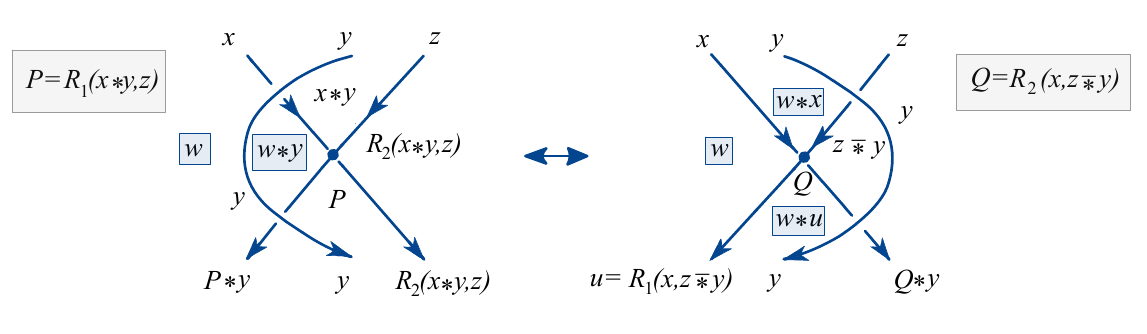}
	\vspace{.2in}
    \caption{3-Cocycle condition from the move $\Omega 4a$}
    \end{center}
\end{figure}

\begin{figure}[H] \label{cocyclesingular3}
	\begin{center}
    \includegraphics[scale=0.9]{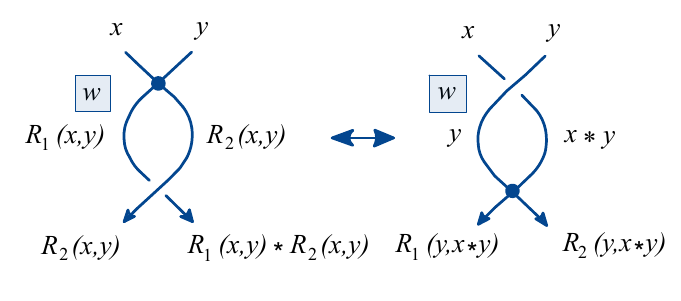}
	\vspace{.2in}
    \caption{3-Cocycle condition the move $\Omega 5$}
    \end{center}
\end{figure}

 Recall that for a quandle $(X, *)$ we know the definition of shadow 3-cocycle $\psi \colon X^3 \to A$ that satisfies the identity
$$
\psi (w, x, y) + \psi (w * y, x* y, z) + \psi (w, y, z) = \psi (w * x,  y, z) + \psi (w, x, z) + \psi (w * z, x * z, y * z),
$$
which comes from the classical third Reidemeister move.

Let $(X,*,R_1,R_2)$ be a singquandle.

\begin{figure}[htbp]
    \centering
    \includegraphics[scale=0.7]{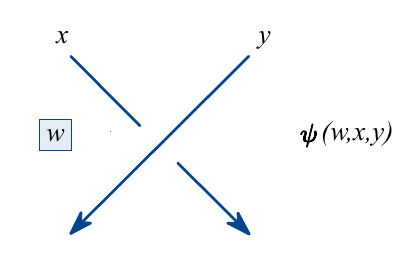}
    \vspace{.2in}
    \caption{The shadow weight $\psi(w,x,y)$ at classical crossing}
 \label{3-cycle}
\end{figure}

\begin{figure}[H]
    \centering
    \includegraphics[scale=0.7]{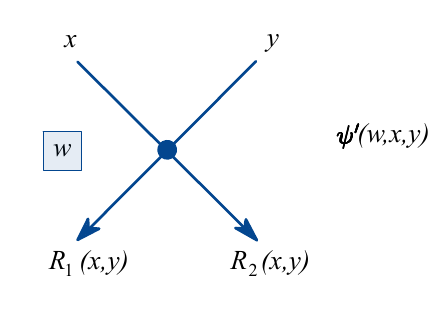}
    \vspace{.2in}
    \caption{The shadow weight $\psi^{\prime}(w,x,y)$  at singular crossing}
 \label{weight}
\end{figure}

\begin{definition}
A \emph{singular shadow 3-cocycle}  is a pair of functions
\[
(\psi, \psi'), \quad \psi, \psi' \colon X^3 \to A,
\]
where $\psi(w,x,y)$ corresponds to classical crossings as in Figure~\ref{3-cycle}  and $\psi'(w,x,y)$ to singular crossings as in Figure~\ref{weight}, which satisfies the following identities
 $$
\psi(w, x, y) + \psi'(w, y, x * y) = \psi'(w, x, y) + \psi(w, R_1(x,  y) , R_2(x,  y))
 $$
 (comes from the relation $\sigma_1 \tau_1 = \tau_1 \sigma_1$);

\begin{eqnarray*}
& \psi(w, x, y) + \psi(w * y, x * y, z) + \psi'(w, y, z) =\\
 &\psi'(w * x, y, z) + \psi(w, x, R_1(y, z)) + \psi(w * R_1(y,  z), x* R_1(y,  z), R_2(y, z))
 \end{eqnarray*}

 (comes from the relation $\sigma_1 \sigma_2 \tau_1 = \tau_2 \sigma_1 \sigma_2$);

 \begin{eqnarray*}
&
\psi'(w, x, y) + \psi(w * R_1(x, y), R_2(x,  y), z) + \psi(w, R_1(x, y), z) =\\
&  \psi(w * x, y, z)  + \psi(w, x, z)  + \psi'(w *  z, x * z, y *  z)
\end{eqnarray*}
 (comes from the relation $\sigma_2 \sigma_1 \tau_2 = \tau_1 \sigma_2 \sigma_1$).

\end{definition}

\noindent
{\bf  State-sum invariant of singular links from $3$-cocycles.}
Let $D$ be a diagram of a singular link $L$. Suppose that the maps
$$
 \psi \colon \mathcal{V} \to A,~~~ \psi' \colon \mathcal{V'} \to A,
$$
define a singular shadow 3-cocycle.
Define
$$
S\Phi_3(D) = \sum_{\mathcal{V}} {\varepsilon}  \psi(w, x, y) +  \sum_{\mathcal{V'}} { \psi'} (w, x, y),
$$
where the first sum is  taken over all classical crossings of $D$, with $\epsilon$ denoting the sign of the crossing, and the second sum is taken over all singular crossings of $D$.

\begin{theorem}
The sum $S\Phi_3(D)$ is an invariant of the singular link $L$.
\end{theorem}

\begin{figure}[H]
	\tiny{
		\centering
		{\includegraphics[scale=0.9]{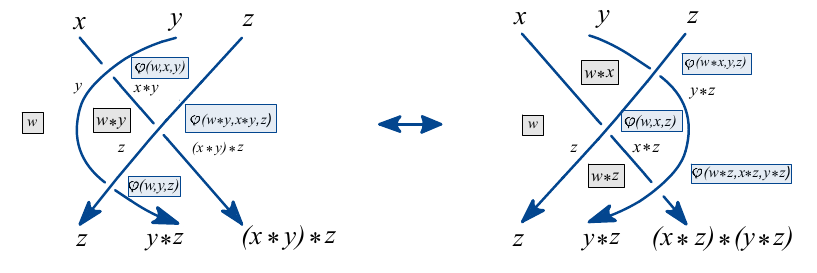}}
		\vspace{.2in}
		\caption{Third Reidemeister move  for classical crossings}
		\label{Rmoves}}
\end{figure}

\begin{figure}[H]
	\tiny{
		\centering
		{\includegraphics[scale=0.64]{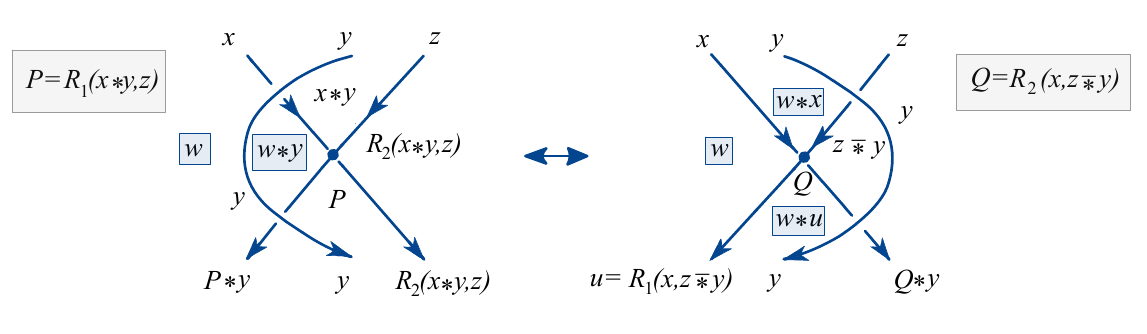}}
		\vspace{.2in}
		\caption{The third generalized Reidemeister move }
		\label{Rmoves}}
\end{figure}

\bigskip


\section{Homology theory of singquandles} \label{Sec8}

At first, recall  a homology theory for racks and quandles.
 The subsequent construction of the chain complex leads to a homology theory for racks and quandles.
This construction was introduced in  \cite{CJKLS} as a variant of the homology of the rack space for a rack.

Let $(X, *)$ be a quandle. For each $n \geq  0$, let $C_n^R(X)$ be the free abelian group generated by $n$-tuples
$(x_1, \ldots, x_n)$ of elements of $X$. For each $n \geq  2$, define $d_n \colon C_n^R(X) \to  C_{n-1}^R(X)$ by
$$
d_n (x_1, \ldots, x_n) = \sum_{i=2}^n (-1)^i [(x_1, \ldots, x_{i-1}, x_{i+1}, \ldots, x_n) - (x_1 * x_i, \ldots, x_{i-1} * x_i, x_{i+1}, \ldots, x_n)]
$$
and set $d_n = 0$ for $n \leq 1$. A simple verification demonstrates that $d_n d_{n+1} = 0$, and hence $C_*^R(X) =\{C_n^R(X), d_n \}$ is a chain complex.

For $n \geq  2$, let $C_n^D(X)$ be the subgroup of $C_n^R(X)$ generated by $n$-tuples $(x_1, \ldots, x_n)$ with $x_i = x_{i+1}$ for some $i \in  \{1, \ldots, n - 1 \}$, and otherwise set $C_n^D(X) = 0$. If $X$ is a quandle, then it follows that $d_n(C_n^D(X)) \subseteq C_{n-1}^D(X)$. Hence, $C_*^D(X) = \{ C_n^D(X), d_n \}$ becomes a sub-complex of $C_*^R(X)$. Let
$$
C_n^Q(X) := C_n^R(X) / C_n^D(X)
$$
and  $C_*^Q(X) = \{ C_n^Q(X), \bar{d}_n \}$ be the quotient complex, where $\bar{d}_n$ is the induced homomorphism.  See \cite{CJKLS} for more details.
 denote by $d_n$ again.

Let $(X,*,R_1, R_2)$ be a singquandle. Assume that $R_1$ is right-invertible, i.e. for any $x,y\in X$ there exists a unique $z$ such that $y=R_1(x,z)$. Denote $z=y\od x$ and $R_2(x,z)=x\dd y$.



Let $A$ be a right $X$-module, i.e. an  abelian group  with an action $\cdot\colon A \times X \to A$ such that
\begin{gather*}
(a_1+a_2) \cdot x=(a_1 \cdot x)+(a_2 \cdot x),\\
(a \cdot x_1) \cdot x_2= (a \cdot x_2) \cdot (x_1 * x_2)=(a\cdot R_1(x_1,x_2))\cdot R_2(x_1,x_2)
\end{gather*}
for any $a, a_1, a_2\in A$, $x, x_1, x_2\in X$.

First of all, for $A$ we will keep in mind one of two examples:
\begin{itemize}
  \item an abelian group $A$ with the trivial action of $X$;
  \item the free module $A=\bZ[S]$ for an $X$-set $S$.
\end{itemize}

Now, let us define the chain spaces of singquandle homology complex.

For $n\ge 1$ denote $C_n(X,A)=A\otimes \bZ[X^{\times n}\times \bZ_n]$. Elements $(a,c_1,\dots, c_n,k)$, $a\in A$, $c_i\in X$, $k\in\{0,\dots,n-1\}$, span $C_n(X,A)$. Define a differential $d\colon C_n(X,A)\to C_{n-1}(X,A)$ by the formulas
\[
d(a,c_1,\dots,c_n,0)=\sum_{i=1}^n(-1)^i[(a,c_1,\dots,c_{i-1},c_{i+1},\dots,c_n,0)-(a\cdot c_i,c_1*c_i,\dots,c_{i-1}*c_i,c_{i+1},\dots,c_n,0)]
\]
and
\begin{multline*}
d(a,c_1,\dots,c_n,k)=\\
\sum_{i=1}^{k-1} (-1)^i[(a,c_1,\dots,c_{i-1},c_{i+1},\dots,c_n,k-1)-(a\cdot c_i,c_1*c_i,\dots,c_{i-1}*c_i,c_{i+1},\dots,c_n,k-1)]+\\
(-1)^k[(a,c_1,\dots,c_{k-1},c_{k+1},\dots,c_n,0)-(a\cdot c_k,c_1*c_k,\dots,c_{k-1}*c_k,c_{k+1}\od c_k,c_{k+2}\dots,c_n,0)]+\\
(-1)^{k+1}[(a,c_1,\dots,c_{k},c_{k+2},\dots,c_n,0)-(a\cdot c_{k+1},c_1*c_{k+1},\dots,c_{k-1}*c_{k+1},c_{k}\dd c_{k+1},c_{k+2}\dots,c_n,0)]+\\
\sum_{i=k+2}^n (-1)^i[(a,c_1,\dots,c_{i-1},c_{i+1},\dots,c_n,k)-(a\cdot c_i,c_1*c_i,\dots,c_{i-1}*c_i,c_{i+1},\dots,c_n,k)]
\end{multline*}
for $1\le k\le n-1$.

\begin{proposition}
\begin{enumerate}

\item
The map $d$ satisfies $d^2=0$.

\item
The space $D^0$ spanned by the elements  $(a,c_1,\dots, c_{i-1}, c, c, c_{i+1},\dots, c_n,0)$  is a subcomplex in $C_*(X,A)$.

\end{enumerate}

\end{proposition}

\begin{proof}
For item (1).  The differential has the form $d=\sum_{i=1}^n (-1)^i(d^l_i-d^r_i)$. A direct check shows that the maps $d^l_i$, $d^r_j$ satisfy the relation:
\[
  d^q_jd^p_i=d^p_id^q_{j+1},\quad i\le j,\quad p,q\in\{l,r\}.
\]
  For example,
\begin{multline*}
 (d^r_k)^2(a,c_1,\dots,c_n,k)=\\
 ((a\cdot c_k)\cdot (c_{k+1}\od c_k),(c_1*c_k)*(c_{k+1}\od c_k),\dots,(c_{k-1}*c_k)*(c_{k+1}\od c_k),c_{k+2},\dots,c_n,0)=\\
 ((a\cdot c_{k+1})\cdot (c_k\dd c_{k+1}),(c_1*c_{k+1})*(c_k\dd c_{k+1}),\dots,(c_{k-1}*c_{k+1})*(c_k\dd c_{k+1}),c_{k+2},\dots,c_n,0)=\\
 d^r_k d^r_{k+1}(a,c_1,\dots,c_n,k).
\end{multline*}
The second equality follows from the relation
\[
  (a\cdot c_k)\cdot (c_{k+1}\od c_k)=(a\cdot c_k)\cdot u = (a\cdot R_1(c_k,u))\cdot R_2(c_k,u)=(a\cdot c_{k+1})\cdot(c_k\dd c_{k+1}),
\]
where $u=c_{k+1}\od c_k$, and the similarly proven relations $(c_i*c_k)*(c_{k+1}\od c_k)=(c_i*c_{k+1})*(c_k\dd c_{k+1})$.

The  relations on $d^l_i$, $d^r_j$ immediately imply $d^2=0$.

For item (2). Consider an element $w=(a,c_1,\dots, c_{i-1}, c, c, c_{i+2},\dots, c_n,0)\in D^0_n$. Then $d^l_j(w),d^r_j(w)\in D^0_{n-1}$ when $j\ne i,i+1$, and $d^l_i(w)=d^l_{i+1}(w)$, $d^r_i(w)=d^r_{i+1}(w)$. Hence,
\[
d(w)=\sum_{j\ne i,i+1}(-1)^j(d^l_j(w)-d^r_j(w))\in D^0_{n-1}.
\]
\end{proof}

\begin{definition}
The homology $H^{SR}_*(X,A)$ of the complex $(C_*(X,A),d)$ is called the \emph{singrack homology} of the singquandle $X$ with coefficients in the $X$-module $A$. The homology
$H^{SQ}_*(X,A)$ of the quotient complex $(C_*(X,A)/D^0,d)$ is called the \emph{singquandle homology} of $X$ with coefficients in $A$.
When $A=\bZ$ is a trivial $X$-module, the groups $H^{SR}_*(X)=H^{SR}_*(X,\bZ)$ and $H^{SQ}_*(X)=H^{SQ}_*(X,\bZ)$ are called the singrack and singquandle homology of $X$ respondingly.
\end{definition}
Singquandle cohomology is defined analogously.

Let $B$ be a left $X$-module, i.e. an abelian group with an action $\cdot\colon X\times B\to B$ such that
\begin{gather*}
  x\cdot(b_1+b_2)=(x\cdot b_1)+(x\cdot b_2),\\
  x_1\cdot(x_2\cdot b)= x_2\cdot((x_1*x_2)\cdot b)=R_1(x_1,x_2)\cdot(R_2(x_1,x_2)\cdot b),
\end{gather*}
for any $b,b_1,b_2\in B$, $x,x_1,x_2\in X$.

Examples of left $X$-modules are abelian groups with trivial action of $X$ and $B=Map(S,\bZ)$ for an $X$-set $S$ with the action
\[
(x\cdot f)(s)=f(s\cdot x),\quad x\in X, s\in S, f\in B.
\]

For $n\ge 1$, consider spaces $C^n(X,B)=Map(X^{\times n}\times \bZ_n, B)$, $n\ge 1$, with the differential $d\colon C^{n-1}(X,B)\to C^n(X,B)$ defined by the formula
\[
df(c_1,\dots,c_n,0)=\sum_{i=1}^n(-1)^i[f(c_1,\dots,c_{i-1},c_{i+1},\dots,c_n,0)-c_i\cdot f(c_1*c_i,\dots,c_{i-1}*c_i,c_{i+1},\dots,c_n,0)]
\]
and
\begin{multline*}
df(c_1,\dots,c_n,k)=\\
\sum_{i=1}^{k-1} (-1)^i[f(c_1,\dots,c_{i-1},c_{i+1},\dots,c_n,k-1)-c_i\cdot f(c_1*c_i,\dots,c_{i-1}*c_i,c_{i+1},\dots,c_n,k-1)]+\\
(-1)^k[f(c_1,\dots,c_{k-1},c_{k+1},\dots,c_n,0)-c_k\cdot f(c_1*c_k,\dots,c_{k-1}*c_k,c_{k+1}\od c_k,c_{k+2}\dots,c_n,0)]+\\
(-1)^{k+1}[f(c_1,\dots,c_{k},c_{k+2},\dots,c_n,0)-c_{k+1}\cdot f(c_1*c_{k+1},\dots,c_{k-1}*c_{k+1},c_{k}\dd c_{k+1},c_{k+2}\dots,c_n,0)]+\\
\sum_{i=k+2}^n (-1)^i[f(c_1,\dots,c_{i-1},c_{i+1},\dots,c_n,k)-c_i\cdot f(c_1*c_i,\dots,c_{i-1}*c_i,c_{i+1},\dots,c_n,k)]
\end{multline*}
for $1\le k\le n-1$.

The complex $C^n(X,B)$ has a subcomplex $C^n_{SQ}(X,B)$ consisting of the cochains $f$ which vanish on the elements of the form $(c_1,\dots, c_{i-1}, c, c, c_{i+1},\dots, c_n,0)$.

\begin{definition}
The cohomology $H_{SR}^*(X,B)$ of the complex $(C^*(X,B),d)$ is called the \emph{singrack cohomology} of the singquandle $X$ with coefficients in the $X$-module $B$. The homology  $H_{SQ}^*(X,B)$ of the  subcomplex $(C^*_{SQ}(X,B),d)$ is called the \emph{singquandle cohomology} of $X$ with coefficients in $B$.

When $B=\bZ$ is a trivial $X$-module, the cohomology $H_{SR}^*(X)=H_{SR}^*(X,\bZ)$ and $H_{SQ}^*(X)=H_{SQ}^*(X,\bZ)$ are called the singrack and singquandle cohomology of $X$ correspondingly.
\end{definition}

\begin{definition}
A cochain $f\in C^2(X,B)$ is \emph{$\Omega5$-compatible} if
\begin{equation}\label{eq:omega5_invariance}
  f(x,y,1)+f(y,x\dd y,0)-f(y\od x,x\dd y,1)-f(x,y\od x,0)=0
\end{equation}
for any $x,y\in X$.
\end{definition}

Let $A$ be a trivial left $X$-module. Then $C^2(X,A)$ is identified with the set of maps $f\colon X\times X\times\bZ_2\to A$. The formulas
\begin{gather}\label{eq:cohomology_to_2cocycle}
  \phi(x,y)=f(x,y,0),\quad \phi'(x,y)=f(x,R_1(x,y),1), \\
  f(x,y,0)=\phi(x,y), \quad f(x,y,1)=\phi'(x,y\od x),
\end{gather}
establish a bijection between $C^2(X,A)$ and pairs of functions $\phi,\phi'\colon X\times X\to A$.

\begin{theorem}\label{thm:cohomology_to_2cocycle}
A pair of functions $(\phi,\phi')$ is a singquandle $2$-cocyle if and only if the corresponding cochain $f\in C^2(X,A)$ is an $\Omega5$-compatible $2$-cocycle and belongs to $C_{SQ}^2(X,A)$.
\end{theorem}

\begin{proof}
Let $f\in C^2(X,A)$ be the cochain that corresponds to $(\phi,\phi')$. Then
\begin{multline*}
  df(x,y,z,0)=-f(y,z,0)+f(y,z,0)+f(x,z,0)-f(x*y,z,0)-f(x,y,0)+f(x*z,y*z,0)=\\
  \phi(x,z)-\phi(x*y,z)-\phi(x,y)+\phi(x*z,y*z).
\end{multline*}
\begin{multline*}
  df(x,y,z,1)=-f(y,z,0)+f(y\od x,z,0)+f(x,z,0)-f(x\dd y,z,0)-f(x,y,1)+f(x*z,y*z,1)=\\
  -\phi(y,z)+\phi(y\od x,z)+\phi(x,z)-\phi(x\dd y,z)-\phi'(x,y\od x)+\phi'(x*z,(y*z)\od(x*z))=\\
  -\phi(R_1(x,u),z)+\phi(u,z)+\phi(x,z)-\phi(R_2(x,u),z)-\phi'(x,u)+\phi'(x*z,u*z),
\end{multline*}
where $u=y\od x$.
\begin{multline*}
  df(x,y,z,2)=-f(y,z,1)+f(y,z,1)+f(x,z,0)-f(x*y,z\od y,0)-f(x,y,0)+f(x*z,y\dd z,0)=\\
  \phi(x,z)-\phi(x*y,z\od y)-\phi(x,y)+\phi(x*z,y\dd z)=\\
  \phi(x,R_1(y,u))-\phi(x*y,u)-\phi(x,y)+\phi(x*R_1(y,u),R_2(y,u)),
\end{multline*}
where $u=z\od y$.
Then the condition $df(x,y,z,0)=0$ is the $2$-cocycle condition for $\phi$, the condition $df(x,y,z,1)=0$ is equivalent to~\eqref{t1}, and $d(x,y,z,2)=0$ is equivalent to~\eqref{t2}.

Since
\begin{multline*}
  f(x,y,1)+f(y,x\dd y,0)-f(y\od x,x\dd y,1)-f(x,y\od x,0)=\\
  \phi'(x,y\od x)+\phi(y,x\dd y)-\phi'(y\od x,(x\dd y)\od(y\od x))-\phi(x,y\od x)=\\
  \phi'(x,u)+\phi(R_1(x,u),R_2(x,u))-\phi'(u,x*u)-\phi(x,u),
\end{multline*}
where $u=y\od x$, $\Omega5$-compatibility of $f$ is equivalent to~\eqref{st}.

The equality $f(x,x,0)=\phi(x,x)$ finishes the proof.
\end{proof}

Let $A$ be an abelian group, and $B=Map(X,A)$ a left $X$-module with the action $(x\cdot f)(y)=f(y*x)$, $x,y\in X$. Any cochain $f\in C^2(X,B)$ is identified with a map $f\colon X\times X\times X\times\bZ_2\to A$ by the formula $f(w,x,y,k)=(f(x,y,k))(w)$, $w,x,y\in X$, $k\in\bZ_2$.
The formulas
\begin{gather}\label{eq:cohomology_to_2cocycle}
  \phi(w,x,y)=f(w,x,y,0),\quad \phi'(w,x,y)=f(w,x,R_1(x,y),1), \\
  f(w,x,y,0)=\phi(w,x,y), \quad f(w,x,y,1)=\phi'(w,x,y\od x),
\end{gather}
establish a bijection between $C^2(X,B)$ and the set of pairs of functions $\phi,\phi'\colon X^3\to A$.

\begin{theorem}\label{thm:cohomology_to_3cochain}
A pair of functions $(\phi,\phi')$ is a singular shadow $3$-cochain if and only if the corresponding cochain $f\in C^2(X,B)$ is an $\Omega5$-compatible $2$-cocycle and belongs to $C_{SQ}^2(X,B)$.
\end{theorem}

The proof is analogous to the proof of Theorem~\ref{thm:cohomology_to_2cocycle}.

\section{Extensions of singquandles and invariant of singular links} \label{Sec9}

In this section, following ideas of \cite{AG, CEGS},  we study extensions of singquandles by quandle modules and dynamical cocycles.
Let $(X,*,R_1,R_2)$ be a singquandle and let $A$ be an abelian group such that $(A, \eta, \tau, \phi)$ is a $X$-quandle module as in \cite{AG, CEGS}.

Let $ \Phi _1, \Phi _2$ be maps from $X \times X$ to $A$.
Let $\eta, \eta', \eta'', \tau, \tau', \tau'' \colon X \times X \times A \to A$, be maps which are homomorphisms of  $A$ for any fixed pair $(x, y) \in X \times X$. For convenience, we will write $\eta_{x,y}(a)$ instead of $\eta(x,y,a)$ and the same for the other functions.
On the set $X \times A$ we define the following operation and maps with the goal that $(X \times A,\triangleright ,S_1,S_2)$ becomes a singquandle (called \emph{dynamical} extension of the singquandle $(X,*,R_1,R_2)$  by the abelian group $A$):
\begin{eqnarray}
(x,a) \triangleright (y,b)&=&(x*y, \eta_{x,y}(a)+\tau_{x,y}(b)+\phi(x,y)), \nonumber\\
S_1((x,a) ,(y,b) ) &=& ((R_1(x,y),\eta'_{x,y}(a) +  \tau'_{x,y}(b) +  \Phi _1(x,y) ),  \nonumber\\
S_2((x,a) ,(y,b) ) &=&(R_2(x,y), \eta''_{x,y}(a) +  \tau''_{x,y}(b) +  \Phi _2(x,y)) ).  \nonumber
\end{eqnarray}
Obviously, for $(X \times A,\triangleright ,S_1,S_2)$ to be a singquandle, there are conditions to be satisfied by the maps $\eta, \eta', \eta'', \tau, \tau', \tau'', \phi, \Phi_1$ and $\Phi_2$.  To give details about these conditions we adopt a diagrammatic point of view which we describe below using beads which makes it practical to come up with the conditions.

\begin{figure}[H]
	\tiny{
		\centering
		{\includegraphics[scale=0.22]{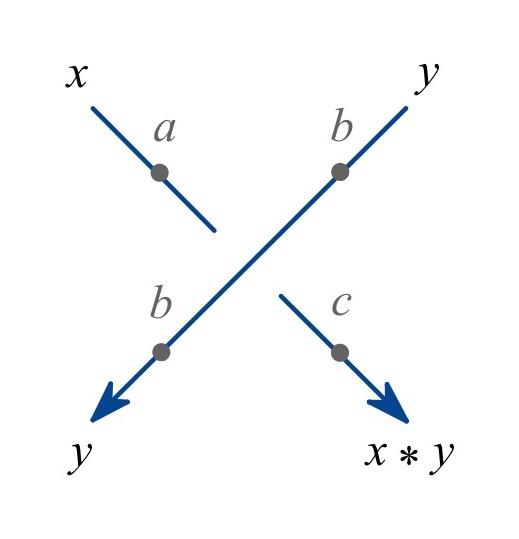}}
		\vspace{.2in}
		\caption{The positive classical crossing with colorings $a, b, c$ }
		\label{clas}}
\end{figure}

If $D$ is a diagram of a singular link, then we define a coloring of arcs of $D$ by elements of $A$ and suppose that our functions satisfy the following relations:

(1) for a positive classical crossing with colorings $a, b, c$ (see Figure~\ref{clas}) we have
$$
c = \eta_{x,y}(a) +  \tau_{x,y}(b) +  \varphi(x,y);
$$

\begin{figure}[H]
	\tiny{
		\centering
		{\includegraphics[scale=0.22]{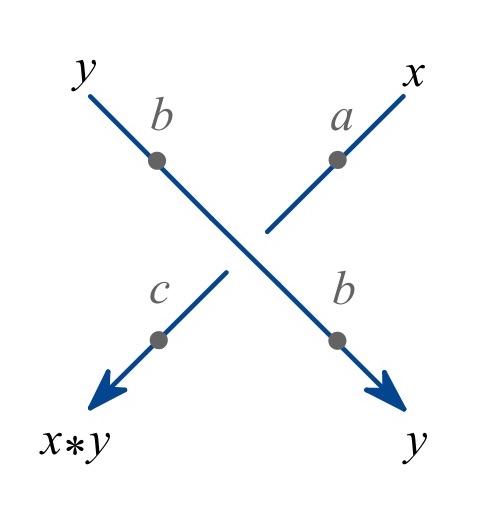}}
		\vspace{.2in}
		\caption{The negative classical crossing with colorings $a, b, c$ }
		\label{negclas}}
\end{figure}

(2) for a negative classical crossing with colorings $a, b, c$ (see Figure~\ref{negclas} ) we have
$$
c = \eta_{x\bar{*} y,y}^{-1}(a) - \eta_{x\bar{*} y,y}^{-1} (\tau_{x\bar{*} y,y}(b)) - \eta_{x\bar{*} y,y}^{-1} (\varphi(x\bar{*} yx,y));
$$

\begin{figure}[H]
	\tiny{
		\centering
		{\includegraphics[scale=0.22]{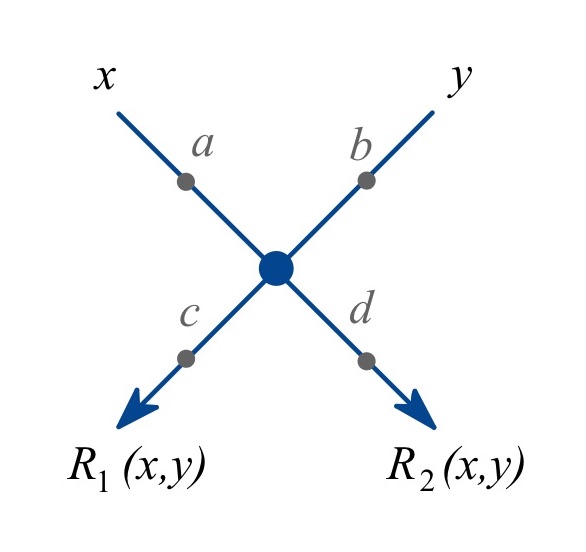}}
		\vspace{.2in}
		\caption{The singular  crossing with colorings $a, b, c$ }
		\label{sing}}
\end{figure}

(3) for a singular crossing with colorings $a, b, c$ (see Figure ~\ref{sing} ) we have two relations
$$
c = \eta'_{x,y}(a) +  \tau'_{x,y}(b) +  \Phi _1(x,y),~~~d  = \eta''_{x,y}(a) +  \tau''_{x,y}(b) +  \Phi _2(x,y).
$$

To construct a singular link invariant, we need to consider classical and singular Reidemeister moves or relations in the singular braid group. We will consider the braid relations
$$
\sigma_1 \sigma_2 \sigma_1 = \sigma_2 \sigma_1  \sigma_2,~~\sigma_2 \sigma_1 \tau_2 = \tau_1 \sigma_2  \sigma_1,
~~\sigma_1 \sigma_2 \tau_1 = \tau_2 \sigma_1  \sigma_2,~~\sigma_1 \tau_1 = \tau_1 \sigma_1.
$$

As we know, from the first relation follows
$$
\eta_{x * y, z} (\eta_{x,y} (a) + \tau_{x,y} (b) + \varphi(x,y)) + \tau_{x * y,z} (c) + \varphi(x * y, z) =
$$
$$
= \eta_{x * z, y * z} (\eta_{x,z} (a) + \tau_{x,z} (c) + \varphi(x,z)) +  \tau_{x * z, y * z} (\eta_{y,z} (b) + \tau_{y,z} (c) + \varphi(y,z)) +
\varphi(x * z, y *z)
$$
for all $x, y, z \in X$ and $a, b, c \in A$.

Let us consider the relation $\sigma_2 \, \sigma_1 \, \tau_2 = \tau_1 \,
\sigma_2 \, \sigma_1$. Suppose that the initial arcs have colorings $a, b, c$ and find the final colorings for  the arcs. For the left hand side of the relation, we have the following Figure~\ref{relation1}.

\begin{figure}[H]
	\tiny{
		\centering
		{\includegraphics[scale=0.24]{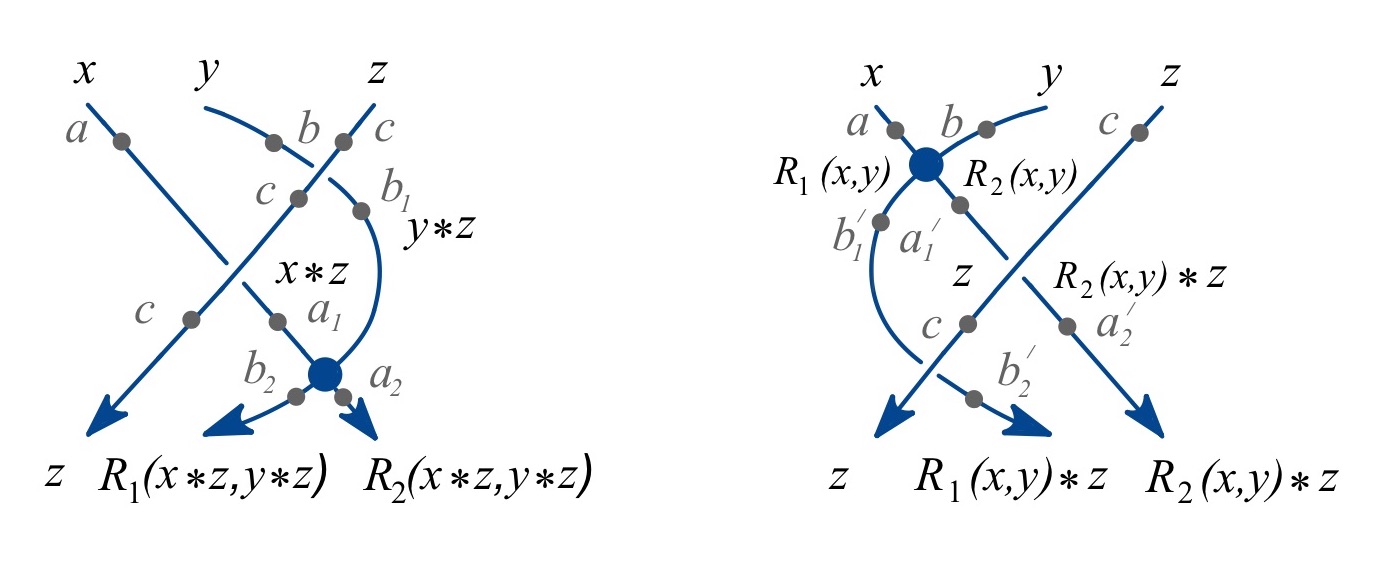}}
		\vspace{.2in}
		\caption{The relation $\sigma_2 \, \sigma_1 \, \tau_2 = \tau_1 \, \sigma_2 \, \sigma_1$ }
		\label{relation1}}
\end{figure}

We can see that the first string is divided into three parts with colorings $a, a_1, a_2$, the second string is divided onto three parts with colorings $b, b_1, b_2$, while  the last string contains only one arc with coloring $c$. We have the following relations
$$
b_1 = \eta_{y,z}(b) +  \tau_{y,z}(c) +  \varphi(y,z),
$$
$$
a_1 = \eta_{x,z}(a) +  \tau_{x,z}(c) +  \varphi(x,z),
$$
$$
b_2 = \eta'_{x*z,y*z}[\eta_{x,z}(a) +  \tau_{x,z}(c) +  \varphi(x,z)] +  \tau'_{x*z,y*z}[\eta_{y,z}(b) +  \tau_{y,z}(c) +  \varphi(y,z)] + \Phi _1 (x*z, y*z),
$$
$$
a_2 = \eta''_{x*z,y*z}[\eta_{x,z}(a) +  \tau_{x,z}(c) +  \varphi(x,z)] +  \tau''_{x*z,y*z}[\eta_{y,z}(b) +  \tau_{y,z}(c) +  \varphi(y,z)] + \Phi _2 (x*z, y*z).
$$

For the right hand side of the relation, 
 from Figure  ~\ref{relation1} we can see that the first string is divided into three parts with colorings $a, a_1', a_2'$, the second string is divided on three parts with colorings $b, b'_1, b'_2$, while  the last string contains only one arc with coloring $c$. We have the following relations
$$
b_1' = \eta'_{x,y}(a) +  \tau'_{x,y}(b) +  \Phi _1(x,y),
$$
$$
a_1' = \eta''_{x,y}(a) +  \tau''_{x,y}(b) + \Phi _2(x,y),
$$
$$
a_2' = \eta_{R_2(x,y),z}[\eta''_{x,y}(a) +  \tau''_{x,y}(b) +  \Phi _2(x,y)] + \tau_{R_2(x,y),z}(c) + \varphi(R_2(x,y),z),
$$
$$
b_2' = \eta_{R_1(x,y),z}[\eta'_{x,y}(a) +  \tau'_{x,y}(b) +  \Phi _1(x,y)] + \tau_{R_1(x,y),z}(c) + \varphi(R_1(x,y),z).
$$

Further, from the relation $\sigma_2 \, \sigma_1 \, \tau_2 = \tau_1 \,
\sigma_2 \, \sigma_1$ follow relations
$$
b_2 = b_2',~~a_2 = a_2'.
$$
Since elements $a, b, c$ are arbitrary we have equalities:
\begin{equation}\label{2-co-1}
\eta'_{x*z,y*z} \eta_{x,z} = \eta_{R_1(x,y),z} \eta'_{x,y},
\end{equation}
\begin{equation}\label{2-co-2}
\tau'_{x*z,y*z} \eta_{y,z} = \eta_{R_1(x,y),z} \tau'_{x,y},
\end{equation}
\begin{equation}\label{2-co-3}
\eta'_{x*z,y*z} \tau_{x,z} + \tau'_{x*z,y*z}  \tau_{y,z} = \tau_{R_1(x,y),z},
\end{equation}
\begin{equation}\label{2-co-4}
\eta'_{x*z,y*z} \varphi(x,z) +  \tau'_{x*z,y*z} \varphi(y,z) + \Phi _1 (x*z, y*z) =
\eta_{R_1(x,y),z}\Phi _1(x,y) +  \varphi(R_1(x,y),z).
\end{equation}

Similarly, from relation $a_2 = a_2'$ we have equalities:
\begin{equation}\label{2-co-5}
\eta''_{x*z,y*z} \eta_{x,z} = \eta_{R_2(x,y),z} \eta''_{x,y},
\end{equation}
\begin{equation}\label{2-co-6}
\tau''_{x*z,y*z} \eta_{y,z} = \eta_{R_2(x,y),z} \tau''_{x,y},
\end{equation}
\begin{equation}\label{2-co-7}
\eta''_{x*z,y*z} \tau_{x,z} + \tau''_{x*z,y*z}  \tau_{y,z} = \tau_{R_2(x,y),z},
\end{equation}
\begin{equation}\label{2-co-8}
\eta''_{x*z,y*z} \varphi(x,z) +  \tau''_{x*z,y*z} \varphi(y,z) + \Phi _2 (x*z, y*z) =
\eta_{R_2(x,y),z}\Phi _2(x,y) +  \varphi(R_2(x,y),z).
\end{equation}

If we find the sum of the (\ref{2-co-4}) and the  (\ref{2-co-8}), we get
$$
(\eta'_{x*z,y*z} +\eta''_{x*z,y*z}) \varphi(x,z) + (\tau'_{x*z,y*z} + \tau''_{x*z,y*z})\varphi(y,z) +  \Phi _1 (x*z, y*z) + \Phi _2 (x*z, y*z) =
$$
$$
= \eta_{R_1(x,y),z} \Phi _1(x,y) + \eta_{R_2(x,y),z}\Phi _2(x,y) + \varphi(R_1(x,y),z) + \varphi(R_2(x,y),z).
$$
We can see that this equality is similar to equality for 2-cocycle.

By analogy, considering the relation $\sigma_1 \, \sigma_2 \, \tau_1 =\tau_2 \,
\sigma_1 \, \sigma_2$ we have that $c_1 = c_1'$ and $b_1 = b_1'$ for all $a, b, c \in A$ and $x, y, z \in X$. From the equality $a_2 = a_2'$
we have
$$
\eta_{x*R_1(y,z), R_2(y,z)} \left( \eta_{x, R_1(y,z)} (a)  + \tau_{x, R_1(y,z)} (\eta'_{y,z} (b) + \tau'_{y,z} (c) + \Phi _1(y,z)) \right) +
$$
$$
+ \tau_{x*R_1(y,z), R_2(y,z)} \left( \eta''_{y,z} (b)  + \tau''_{y,z} (c) + \Phi _2(y,z) \right) + \varphi(x * R_1(y,z), R_2(y,z) =
$$
$$
=\eta_{x * y, z} (\eta_{x,y} (a) + \tau_{x,y} (b) + \varphi(x,y)) + \tau_{x * y,z} (c) + \varphi(x * y, z)
$$
for all $x, y, z \in X$ and $a, b, c \in A$.

\begin{figure}[H]
	\tiny{
		\centering
		{\includegraphics[scale=0.24]{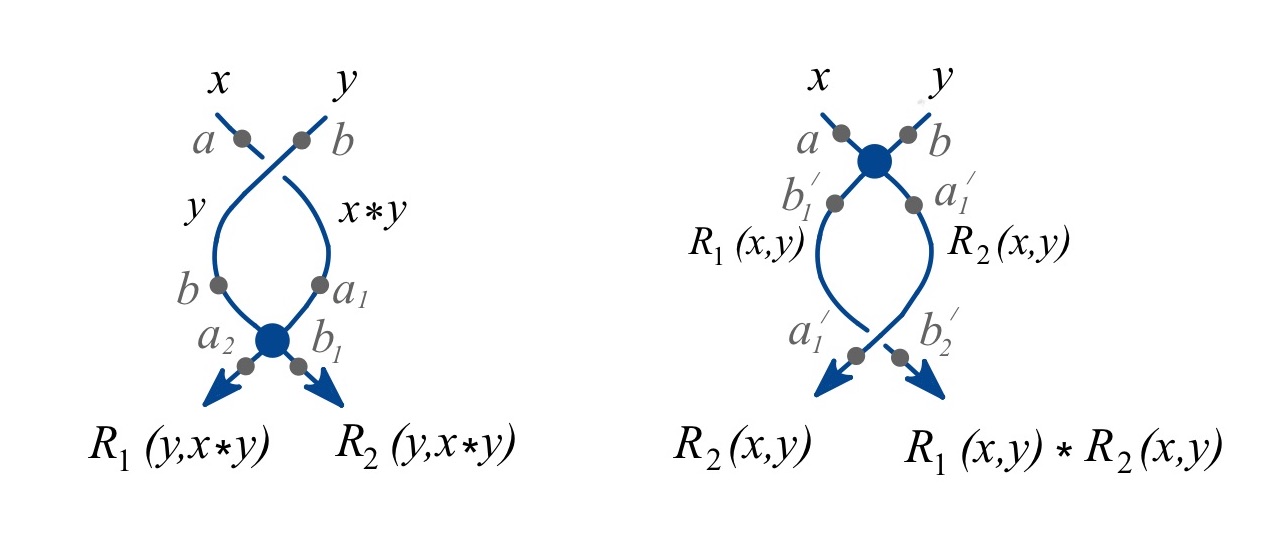}}
		\vspace{.2in}
		\caption{The relation $\sigma_1 \,  \tau_1 =\tau_1 \, \sigma_1$ }
		\label{relation2}}
\end{figure}

From the relation $\sigma_1 \,  \tau_1 =\tau_1 \, \sigma_1$   (see Figure~\ref{relation2}), we have

$$
a_1 = \eta_{x,y}(a) +  \tau_{x,y}(b) +  \varphi(x,y),
$$

$$
a_2 = \eta'_{y,x*y}(b)+ \tau'_{y,x*y} [\eta_{x,y}(a) +  \tau_{x,y}(b) +  \varphi(x,y)]+\Phi _1 (y, x*y),
$$

$$
b_1= \eta''_{y,x*y}(b)+  \tau''_{y,x*y}[\eta_{x,y}(a) +  \tau_{x,y}(b) +  \varphi(x,y)] + \Phi _2 (y, x*y),
$$

$$
b_1' = \eta'_{x,y}(a) +  \tau'_{x,y}(b) +  \Phi _1(x,y),
$$

$$
a_1' = \eta''_{x,y}(a) +  \tau''_{x,y}(b) + \Phi _2(x,y),
$$

$$
b_2' = \eta_{R_1(x,y), R_2(x,y)}[\eta'_{x,y}(a) +  \tau'_{x,y}(b) +  \Phi _1(x,y)] + \tau_{R_1(x,y), R_2(x,y)}[ \eta''_{x,y}(a) +  \tau''_{x,y}(b) + \Phi _2(x,y)]  + \varphi(R_1(x,y), R_2(x,y)).
$$

 From relation $a_2 = a_1'$ we have equalities:

\begin{equation}\label{3-co-1}
\tau'_{y,x*y} \eta_{x,y} = \eta''_{x,y},
\end{equation}

\begin{equation}\label{3-co-2}
\eta'_{y,x*y} + \tau'_{y,x*y} \tau_{x,y}= \tau ''_{x,y},
\end{equation}

\begin{equation}\label{3-co-3}
\tau'_{y,x*y} \varphi(x,y)+\Phi _1 (y, x*y)= \Phi _2(x,y).
\end{equation}

 From relation $b_1 = b_2'$ we have equalities:

\begin{equation}\label{4-co-1}
\tau''_{y,x*y}\eta_{x,y}= \eta_{R_1(x,y), R_2(x,y)}\eta'_{x,y}+ \tau_{R_1(x,y), R_2(x,y)} \eta''_{x,y},
\end{equation}

\begin{equation}\label{4-co-2}
 \tau''_{y,x*y} \tau_{x,y}=  \eta_{R_1(x,y), R_2(x,y)} \tau'_{x,y} + \tau_{R_1(x,y), R_2(x,y)} 
\end{equation}

\begin{equation}\label{4-co-3}
 \tau''_{y,x*y} \varphi(x,y) + \Phi _2 (y, x*y)= \eta_{R_1(x,y), R_2(x,y)}  \Phi _1(x,y) + \tau_{R_1(x,y), R_2(x,y)} \Phi _2(x,y) + \varphi(R_1(x,y), R_2(x,y)).
\end{equation}

If we take the sum of equation (\ref{3-co-3}) and equation  (\ref{4-co-3}), we get

$$
(\tau'_{y,x*y}+ \tau''_{y,x*y}) \varphi(x,y)+\Phi _1 (y, x*y)+\Phi _2 (y, x*y)=
$$

$$
\eta_{R_1(x,y), R_2(x,y)}  \Phi _1(x,y) +(1+ \tau_{R_1(x,y), R_2(x,y)}) \Phi _2(x,y) + \varphi(R_1(x,y), R_2(x,y)).
$$

We can see that this equality is similar to equality for 2-cocycle. 


The following two examples we distinguish two pairs of singular knots using the state-sum invariant.
\begin{example}
Consider the following two singular knots $K$ (with no classical crossings) and $L$ which is the closure of $\tau_1 \sigma_1 \tau_1$ (see the Figure  \ref{coloringlabels}).  The coloring equations are
\begin{align*}
K:&\quad y=R_2(x,y),\quad z=R_1(x,y),\quad
      w=R_2(z,w),\quad x=R_1(z,w);\\
L:&\quad u=R_1(x,z),\quad y=R_2(x,z),\quad
      v=u \ast y,\quad
      x=R_1(y,v),\quad z=R_2(y,v).
\end{align*}

\begin{figure}[H]
	\tiny{
		\centering
		{\includegraphics[scale=0.35]{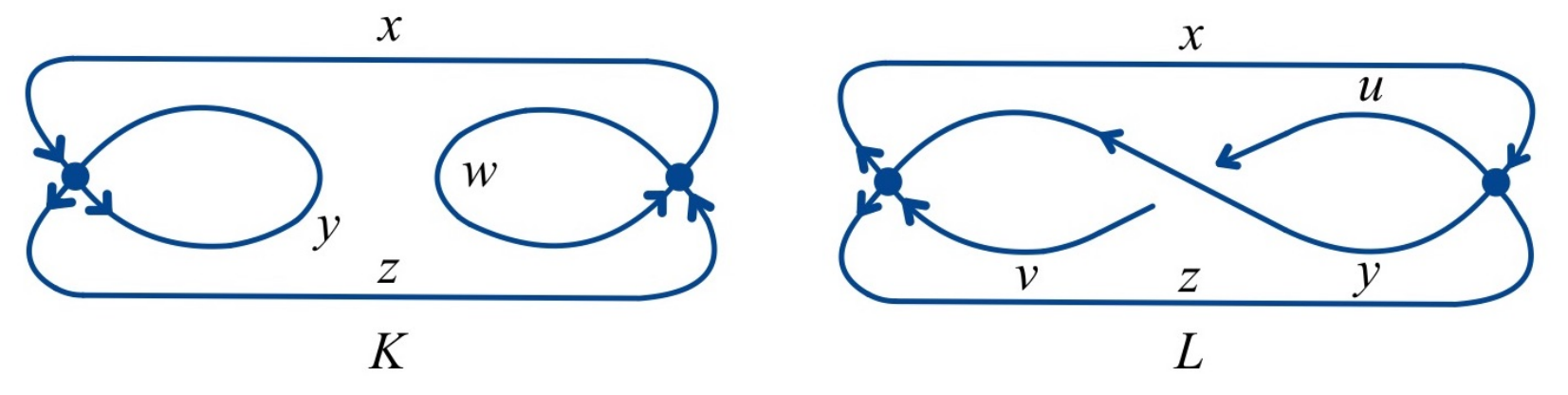}}
		\vspace{.2in}
		\caption{Two singular knots $K$ and $L$ with coloring labels}
		\label{coloringlabels}}
\end{figure}

Let $X=\bZ_6$ with the oriented singquandle of Example~7.1(1) of \cite{CCEH}:
\[
x\ast y=2y-x,\qquad R_1(x,y)=3+2x-y,\qquad R_2(x,y)=3+x .
\]
The coloring equations of $K$ imply that $x=z$ and $w=y=x+3$, while the coloring equations of $L$ imply $z=x$ and $y=u=v=x+3$.  We then obtain $ |\mathrm{Col}_X(K)| =|\mathrm{Col}_X(L)|=6$.  So the coloring invariant by $X$ does not
distinguish $K$ and $L$.  We now compute the state-sum cocycle invariant.
Recall that given a diagram $D$, the invariant is defined by
\[
\Phi_{\phi,\phi'}(D)=\sum_{\mathcal{C}\in \mathrm{Col}_X(D)} t^{\,W(\mathcal{C})}, \; \textit{where} \qquad
W(\mathcal{C})=\sum_{\text{crossings}} (\text{weight}).
\]
For our two singular knots $K$ and $L$, we have:
\begin{align*}
W_K&=\phi'(x,y)+\phi'(z,w),\\
W_L&=\phi'(x,z)+\phi(u,y)+\phi'(y,v).
\end{align*}

Now let $A$ be the abelian group $A=\bZ_6$.  We have  the cocycles with coefficients in $A$ given by

\[
\phi(x,y)=2x+3x^2-2y-xy-2y^2,\qquad \phi'(x,y)=3+x+x^2+2y-xy.
\]

We have
\[
\phi'(x,x+3)=3+x+x^2+2x+6-x^2-3x=9\equiv 3,\qquad
\phi'(x,x)=3+3x,\qquad \phi(x,x)=0 .
\]
Hence $W_K=3+3=0$ for every coloring of $K$, and
\[
W_L=\phi'(x,x)+\phi(y,y)+\phi'(x+3,x+3) =(3+3x)+0+\bigl(3+3(x+3)\bigr)=3
\]
for every coloring of $L$. Therefore $\Phi(K)=6$ and $\Phi(L)=6 t^3$, and thus the state sum invariant distinguish $K$ and $L$.

\end{example}

\begin{example}
In this example we show that the singular knots
\[
K=\cl(\sigma_1^2\tau_1\tau_2)\qquad\text{and}\qquad L=\cl(\sigma_1\tau_2\sigma_1\tau_2)
\]
have the same number of colorings by the oriented singquandle
$X=\bZ_{10}$  but different state-sum cocycle
invariants with coefficients in $\bZ_4$.

Let $X=\bZ_{10}$ be the singquandle with
\[
x\ast y=3x-2y,\qquad R_1(x,y)=x,\qquad R_2(x,y)=y.
\]

\begin{figure}[H]
	\tiny{
		\centering
		{\includegraphics[scale=0.8]{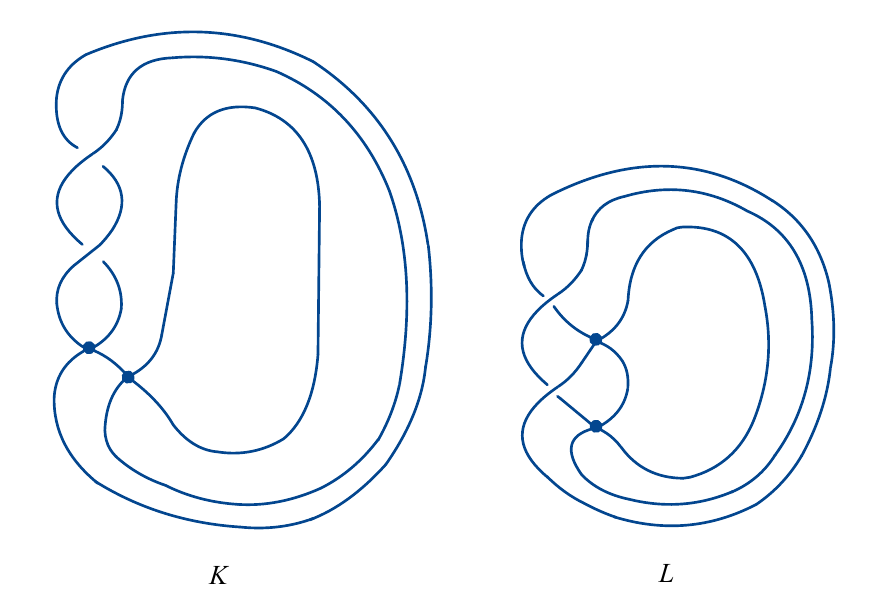}}
		\vspace{.2in}
		\caption{The singular knots $K=\cl(\sigma_1^2\tau_1\tau_2)$ and $L=\cl(\sigma_1\tau_2\sigma_1\tau_2)$}
		\label{pic14}}
\end{figure}
From the braid forms of $K$ and $L$, if we color the top strings by $(x,y,z)$, we then get the bottom colors $(3x-2y, 7y-6x,z)$ thus the colors are of the form $(x,x,z)$ and $(x,x+5,z)$ giving a total colorings of $200$ for both singular knots.  Now let the cocycles be $\phi,\phi'\colon \bZ_{10}\times\bZ_{10}\to\bZ_4$ be
\[
\phi(x,y)=(x-y)(y-x),\qquad \phi'(x,y)=1+2x+3x^2+y^2 .
\]
For $x\in\bZ_{10}$ write $p_x\in\{0,1\}$ for its parity, which is well defined
because $10$ is an even number.   $\phi$ and $\phi'$ are well defined modulo $4$, and
\[
\phi(x,y)=-\bigl(p_x-p_y\bigr)^2=\begin{cases}0,& p_x=p_y,\\ 3,& p_x \neq p_y,\end{cases}
\qquad
\phi'(x,y)=1+p_x+p_y.
\]

For a coloring $(x,y,z)$ with $y=x+5\varepsilon$.  Since $5$ is odd,
\[
p_y\equiv p_x+\varepsilon\pmod 2,\qquad\text{and}\qquad
\phi(x,y)=\phi(y,x)=-\varepsilon=3\varepsilon \pmod 4 .
\]
Also, along the braid we have $x\ast y=3x-2y=x-10\varepsilon=x$. So after the
first $\sigma_1$ the colors are $(y,x,z)$, and after the second they are
$(x,y,z)$ again.\\


{\bf The weight of a coloring of $K$}
Following the braid $\sigma_1\sigma_1\tau_1\tau_2$ from the top:
\begin{center}
\renewcommand{\arraystretch}{1.25}
\begin{tabular}{c|c|c|c}
crossing & colors before & incoming pair & weight\\ \hline
$\sigma_1$ & $(x,y,z)$ & $(x,y)$ & $\phi(x,y)=3\varepsilon$\\
$\sigma_1$ & $(y,x,z)$ & $(y,x)$ & $\phi(y,x)=3\varepsilon$\\
$\tau_1$ & $(x,y,z)$ & $(x,y)$ & $\phi'(x,y)=1+p_x+p_y$\\
$\tau_2$ & $(x,y,z)$ & $(y,z)$ & $\phi'(y,z)=1+p_y+p_z$
\end{tabular}
\end{center}
Hence
\[
W_K=6\varepsilon+2+p_x+2p_y+p_z\equiv 2+2\varepsilon+p_x+2p_y+p_z\pmod 4.
\]


{\bf The weight of a coloring of $L$}
Following the braid $\sigma_1\tau_2\sigma_1\tau_2$ from the top:
\begin{center}
\renewcommand{\arraystretch}{1.25}
\begin{tabular}{c|c|c|c}
crossing & colors before & incoming pair & weight\\ \hline
$\sigma_1$ & $(x,y,z)$ & $(x,y)$ & $\phi(x,y)=3\varepsilon$\\
$\tau_2$ & $(y,x,z)$ & $(x,z)$ & $\phi'(x,z)=1+p_x+p_z$\\
$\sigma_1$ & $(y,x,z)$ & $(y,x)$ & $\phi(y,x)=3\varepsilon$\\
$\tau_2$ & $(x,y,z)$ & $(y,z)$ & $\phi'(y,z)=1+p_y+p_z$
\end{tabular}
\end{center}
Hence
\[
W_L= 2+2\varepsilon+p_x+p_y+2p_z\pmod 4 .
\]
Now a counting argument gives the following:
\[
\Phi_{\phi,\phi'}(K)=50 t+100 t^2+50 t^3,\qquad
\Phi_{\phi,\phi'}(L)=50+50 t+50 t^2+50 t^3 .
\]
In particular $\Phi_{\phi,\phi'}(K)\neq\Phi_{\phi,\phi'}(L)$, so the singular
knots $K$ and $L$ are not equivalent, although
$|\mathrm{Col}_X(K)|=|\mathrm{Col}_X(L)|=200$.

\end{example}


\begin{ack}
The authors would like to thank Professor Manturov for fruitful discussions and for raising the question \ref{ques} item (1).

Valery G. Bardakov and Tatyana A. Kozlovskaya are supported by the Ministry of Science and Higher Education of Russia (agreement No. 075-02-2026-1339)
\end{ack}
\medskip

\section*{Tool use}
This paper was produced by the authors without the use of generative AI in any form.

\end{document}